\documentclass{amsart}
\usepackage[T1]{fontenc}

\usepackage[utf8]{inputenc}
\IfFileExists{ot2enc.def}{\usepackage[OT2,T1]{fontenc}}{\usepackage[T1]{fontenc}}
\usepackage{amsmath,amsfonts,amsthm, amssymb}
\usepackage[all]{xy}
\usepackage[]{graphicx}
\usepackage{tikz}
\usepackage{hyperref}
\hypersetup{
	colorlinks=true,
	linkcolor=black,
	filecolor=magenta,      
	urlcolor=cyan,
	citecolor=blue,
}

\IfFileExists{faktor.sty}{\usepackage{faktor}}{}
\usepackage{mathtools} 
\usepackage{tikz-cd}
\usepackage{mathrsfs}
\usepackage{cleveref}
\IfFileExists{mathabx.sty}{\usepackage{mathabx}}{}
\IfFileExists{extarrows.sty}{\usepackage{extarrows}}{}

\theoremstyle{definition}
\newtheorem{definition}{Definition}[subsection]

\newtheorem*{notation}{Notation}
\newtheorem{remark}{Remark}[subsection]

\theoremstyle{plain}
\newtheorem{proposition}{Proposition}[subsection]
\newtheorem{lemma}{Lemma}[subsection]
\newtheorem{theorem}{Theorem}[subsection]
\newtheorem{corollary}{Corollary}[theorem]
\newtheorem{mainthm}{Theorem}

\newtheoremstyle{named} 
{}{}                  
{\itshape}            
{}                    
{\bfseries}           
{.}                   
{.5em}                
{\thmname{#1}\thmnumber{ #2}\thmnote{ \textnormal{#3}}}  

\theoremstyle{named}
\newtheorem{conjecture}{Conjecture}
\newtheorem{maincor}{Corollary}

\newtheoremstyle{named} 
{}{}                  
{\itshape}            
{}                    
{\bfseries}           
{.}                   
{.5em}                
{\thmname{#1}\thmnumber{ #2}\thmnote{ \textnormal{#3}}}  

\theoremstyle{named}

\DeclareMathOperator{\Gal}{Gal}

\DeclareMathOperator{\spec}{Spec}
\DeclareMathOperator{\Pic}{Pic}

\DeclareMathOperator{\divi}{div}

\DeclareMathOperator{\rk}{rk}
\DeclareMathOperator{\car}{char}
\DeclareMathOperator{\Cl}{Cl}

\DeclareMathOperator{\Jac}{Jac}

\DeclareMathOperator{\Id}{Id}

\DeclareMathOperator{\Het}{H^{1}_{\text{et}}}
\DeclareMathOperator{\Aut}{Aut}

\newcommand{\F}{\mathbb{F}}

\newcommand{\Z}{\mathbb{Z}}
\newcommand{\Q}{\mathbb{Q}}
\newcommand{\R}{\mathbb{R}}

\newcommand{\bigG}{\mathcal{G}}

\newcommand{\bigO}{\mathcal{O}}

\newcommand{\OKs}{\mathcal{O}_{K, S}}

\newcommand{\hC}{\widehat{h}}

\newcommand{\E}{\mathcal{E}}
\newcommand{\Pj}{\mathbb{P}}

\newcommand{\OK}{\mathcal{O}_K}

\newcommand{\Kbar}{\overline{K}}

\newcommand{\Norm}[2]{\operatorname{N}_{#1/#2}}

\newcommand{\disc}{\text{disc}}

\IfFileExists{ot2enc.def}{
\DeclareSymbolFont{cyrletters}{OT2}{wncyr}{m}{n}
\DeclareMathSymbol{\Sha}{\mathalpha}{cyrletters}{"58}
}{\newcommand{\Sha}{\mathrm{III}}}

\NewDocumentCommand{\Asymp}{o}{
	\mathrel{\asymp_{\IfNoValueTF{#1}{\text{unif}}{#1}}}
}

\NewDocumentCommand{\Ll}{o}{
	\mathrel{\ll_{\IfNoValueTF{#1}{\text{unif}}{#1}}}
}

\newcommand\quotient[2]{
	\mathchoice
	{
		\text{\raise1ex\hbox{$#1$}\Big/\lower1ex\hbox{$#2$}}
	}
	{
		#1\,/\,#2
	}
	{
		#1\,/\,#2
	}
	{
		#1\,/\,#2
	}
}

\newcommand{\hooklongrightarrow}{\lhook\joinrel\longrightarrow}

\newcommand{\xdashrightarrow}[2][]{\ext@arrow 0359\rightarrowfill@@{#1}{#2}}
\def\rightarrowfill@@{\arrowfill@@\relax\relbar\rightarrow}
\def\arrowfill@@#1#2#3#4{
	$\m@th\thickmuskip0mu\medmuskip\thickmuskip\thinmuskip\thickmuskip
	\relax#4#1
	\xleaders\hbox{$#4#2$}\hfill
	#3$
}

\renewcommand{\hooklongrightarrow}{\lhook\joinrel\longrightarrow}

\title[Integral points on elliptic curves]{On the arithmetic of integral points on elliptic curves}
\author{Camille Amoyal}
\email{camille.amoyal@cyu.fr}
\date{\today}

\begin{document}

\begin{abstract}
In this article, we study cubic covers of elliptic curves with a rational point of order two by genus-two curves, ramified above a single rational point. We construct their arithmetic Galois closures and determine the ranks of the Jacobians of the twists arising from an explicit version of the Chevalley-Weil descent theorem. Then, we apply the uniform Mordell-Lang theorem for curves in order to derive bounds for the number of integral points on Legendre elliptic curves, and then for a general elliptic curve. In particular, for a fixed $\epsilon > 0$, at least one of the bound predicted by Lang's conjecture and Schmidt's conjecture is satisfied, and Schmidt's conjecture holds for elliptic curves $E/K$ containing a non-trivial $K$-rational torsion point.
\end{abstract}

\maketitle

\tableofcontents

\section{Introduction}

Let $K$ be a number field. We denote by $M_K$ (resp. $M_K^\infty$) the set of places (resp. archimedean places) of $K$, and we set $d=[K:\Q]$. Let $S\subseteq M_K$ be a finite subset containing $M_K^\infty$. For an elliptic curve $E/K$, write $\Delta_{E/K}$ and $N_{E/K}$ for, respectively, its minimal discriminant and conductor ideals, and put $D_{E/K}=\Norm{K}{\Q}\Delta_{E/K}$, $N_{E/K}=\Norm{K}{\Q}N_{E/K}$ and $r_E(K)=\rk_{\Z}E(K)$. 

A quasi-minimal Weierstrass model is an equation:
\[
E:y^2=x^3+Ax+B,\qquad A,B\in\OK
\]
for which $\left|\Norm{K}{\Q}\Delta_{(A,B)} \right|$ is minimal among all integral short Weierstrass models of the same elliptic curve, where $\Delta_{(A,B)}= -16(4A^3+27B^2)$. 

\medskip

Let $E$ be an elliptic curve defined over $K$. Let \(\mathcal{W}:f(x,y)=0\) be an integral Weierstrass model of the elliptic curve \(E/K\), where \(f\in\mathcal O_K[x,y]\). Denote by \(\overline{\mathcal{W}}\) the associated projective Weierstrass scheme over \(\mathcal O_{K,S}\) and by \(O\) the image of its section at infinity. The set of \(S\)-integral points on \(\mathcal{W}\) is:
\[
\mathcal{W}(\mathcal O_{K,S}) = (\overline{\mathcal{W}}\setminus O)(\mathcal O_{K,S}) = \{(x,y)\in\mathcal O_{K,S}^2:f(x,y)=0\}
\]

Siegel's theorem implies that the number of $S$-integral points is finite. Lang conjectured the following uniform bound:

\begin{conjecture}{(Lang's conjecture on the number of integral points, \cite{LangElliptic}, \cite{SilvermanCatalan})}
\label{intro:LangConjectureIntegral}
There exists a constant $c(K)>1$ such that, for every elliptic curve $E/K$ given by a quasi-minimal Weierstrass model and every finite set $S$ containing $M_K^\infty$, one has:
$$\#\{P\in E(K)\setminus\{0_E\}\;|\;x(P)\in\OKs\}\leq c(K)^{1+\#S+r_E(K)}$$
\end{conjecture}

Let $h$ be the absolute logarithmic Weil height on $\Pj^1(\overline{\Q})$, with respect to $\bigO_{\Pj^1}(1)$, put $h_K=d h$, and set:
$$h_K(E)=\frac{1}{12}\max\left(1,\log D_{E/K},h_K(j_E)\right)$$

\begin{conjecture}{(Lang's conjecture on the canonical height, \cite{LangElliptic}, \cite{SilvermanCatalan})}
\label{intro:LangConjectureHeight}
There exists a constant $c_1(K)>0$ such that, for every elliptic curve $E/K$ and every non-torsion point $P\in E(K)$, one has:
$$\hC_{E,0_E}(P)\geq c_1(K)h_K(E)$$
\end{conjecture}

Conjecture \ref{intro:LangConjectureHeight} implies Conjecture \ref{intro:LangConjectureIntegral}.
Several results towards these conjectures have already been obtained, in particular through the work of Silverman (\cite{SilvermanCatalan}), Gross-Silverman (\cite{GrossSilverman}) and Hindry-Silverman (\cite{hindrysilverman}). In particular, assuming a weak version of Szpiro conjecture (or, a fortiori, of the $abc$ conjecture), the latter prove Lang's conjectures \ref{intro:LangConjectureIntegral} and \ref{intro:LangConjectureHeight}. More precisely, they obtain a bound for the number of integral points of quasi-minimal elliptic curves with order $c(K)^{\#S+(1+\rk_{\Z}(E(K))\sigma_{E/K}}$, where $c(K) > 0$ depends only on $K$, and $\sigma_{E/K} = \frac{\log \left(D_{E/K} \right)}{\log \left(N_{E/K} \right)}$ is the Szpiro's ratio of $E/K$. 

For an integral Weierstrass equation $f(x,y)=0$ defining an elliptic curve over $K$, let $D(f)=|\Norm{K}{\Q}\Delta(f)|$, where $\Delta(f)$ denotes the Weierstrass discriminant of the chosen model. In particular, if $f(x,y)=y^2-g(x)$, where $g\in\mathcal O_K[x]$ is a monic cubic polynomial, then $\Delta(f)=16\operatorname{disc}(g)$.  Schmidt conjectured an upper bound for the number of integral points of an elliptic curve $E/K$, in terms of the height of the Weierstrass model defining $E/K$:

\begin{conjecture}{(Schmidt's conjecture, \cite{schmidt})}
\label{intro:SchmidtDiscriminant}
For every $\epsilon > 0$, there exists a constant $C(K,\epsilon)>0$ such that, for every elliptic curve $E/K$ given by a Weierstrass model $f(x, y)=0$ with integral coefficients, the following inequality holds:
$$\#E(\OK)\leq C(K,\epsilon)D(f)^\epsilon$$
\end{conjecture}

Evertse-Silverman (\cite{ES86}) proved that $\#\,E(\OK)\ \ll_{K,\epsilon}\ D(f)^{\frac{1}{2}+\epsilon}$, while Helfgott-Venkatesh (\cite{HV}) subsequently improved the exponent $\frac{1}{2}+\epsilon$ to $\theta+\epsilon$, with an explicit constant $\theta \approx  0.20070\dots$.

Using a strategy combining the construction of cubic covers of elliptic curves by genus $2$ curves, using descent method to give an explicit version of the Chevalley-Weil theorem, bounding the ranks of the twisted Jacobians arising from Chevalley-Weil descent theorem and applying the uniform Mordell-Lang theorem for curves, we obtain the results stated below.

\medskip

We first introduce the notation used in Theorem \ref{thm:thA}. Let $K$ be a number field, $S \subseteq M_K$ be a finite subset containing $M_K^\infty$, and let $t \in K \setminus \{0, 1 \}$.
Put $S^+=S\cup\{v:v\mid2\}$. Consider the elliptic curves $E_t:y^2=x(x+1)(x+t)$ and $Q_t:Y^2=X^3-27X+54(1-2t)$. For a point $P=(x_P,y_P)\in E_t(\mathcal O_{K,S})$, put $F_P(U)=U^3-3U-2-4x_P$. Whenever $F_P$ is irreducible over $K$, let $\chi_P\in H^1(K,S_3)$ be the class determined by the Galois action on its three roots, and consider the finite set:
\[
 \Theta_{t,S}^{*,\mathrm{irr}} := \left\{ \chi_P: P\in E_t(\mathcal O_{K,S}),\ F_P\text{ is irreducible over }K \right\}
\]
For $\chi=\chi_P\in\Theta_{t,S}^{*,\mathrm{irr}}$,
we put $L_\chi=K[U]/(F_P(U))$, whose $K$-isomorphism class depends only on $\chi$. 
Finally, write $r_{E}(K) = \rk_{\Z} E(K)$, $r_{Q_t}(K)=\rk_{\mathbb Z}Q_t(K)$ and $r_{Q_t}(L_\chi)=\rk_{\mathbb Z}Q_t(L_\chi)$.
Moreover, we set:
$$E_t(\OKs) := \{ (x, y) \in \OKs^2 \; | \; y^2=x(x+1)(x+t) \}$$
including when $t \notin \OKs$.

\begin{mainthm}
\label{thm:thA}
There are absolute constants $c_2,c_3>1$ with the following property. For every number field \(K\) and every finite set \(S\subseteq M_K\) containing all archimedean places, one has:
\begin{align*}
 \#E_t(\mathcal O_{K,S}) &\leq c_2^{1+r_E(K)+r_{Q_t}(K)} +c_3^{1+r_E(K)}
 \sum_{\chi\in\Theta_{t,S}^{*,\mathrm{irr}}} c_3^{r_{Q_t}(L_\chi)-r_{Q_t}(K)}
\end{align*}
and:
\begin{align*} 
|\Theta_{t,S}^{*,\mathrm{irr}}| &\leq 2^{r_E(K)+1}\bigl(3^{|S^+|+1}-1\bigr)
\end{align*}
\end{mainthm}

\begin{mainthm}
\label{introeng:SzpiroSchmidtGeneral}
Let $K$ be a number field. Fix $\epsilon>0$. There exist constants $c(K,\epsilon)>0$ and $C(K,\epsilon)>1$ such that, for every elliptic curve $E/K$ given by a quasi-minimal Weierstrass model, at least one of the following assertions holds:
\begin{itemize}
\item Every non-torsion point $P\in E(K)$ satisfies $\hC_{E,0_E}(P)\geq c(K,\epsilon)h_K(E)$.
\item For every finite set $S$ containing $M_K^\infty$, one has:
$$\#E(\OKs)\leq C(K,\epsilon)^{1+\#S}D_{E/K}^\epsilon$$
\end{itemize}
\end{mainthm}

\begin{maincor}
\label{intro:cor1}
Fix $\epsilon>0$. There exists $C(K,\epsilon)>1$ such that every quasi-minimal Weierstrass model of $E/K$ satisfies:
$$\#E(\OKs)\leq\max\left(C(K,\epsilon)^{1+\#S+r_E(K)},C(K,\epsilon)^{1+\#S}D_{E/K}^\epsilon\right)$$
\end{maincor}

\begin{maincor}
\label{intro:cor2}
Fix $\epsilon>0$. There exists a constant $C(K,\epsilon)>1$ such that every integral Weierstrass model $\mathcal{W}$ of an elliptic curve defined over $K$, given by a cubic equation $f(x,y)=0$ with $f\in\OK[x,y]$, satisfies the following bound:
$$\# \mathcal{W}(\OKs)\leq C(K,\epsilon)^{1+\#S+r_E(K)}D(f)^\epsilon$$
\end{maincor}

\begin{maincor}
\label{intro:cor3}
Fix $\epsilon>0$. There exists a constant $C(K,\epsilon)>1$ such that, for every integral Weierstrass model $\mathcal{W}$ of an elliptic curve defined over $K$ and admitting a non-trivial $K$-rational torsion point, given by a cubic equation $f(x,y)=0$ with $f\in\OK[x,y]$, one has:
$$\#\mathcal{W}(\OKs)\leq C(K,\epsilon)^{1+\#S}D(f)^\epsilon$$
\end{maincor}

\subsection*{Organization of the article}
 In Section \ref{sec:strategy}, we recall basic notions on twists and torsors, and we give an overview of the proof strategy on which this article is based. In Section \ref{sec:ExplicitChevalleyWeil}, we give a version of the Chevalley-Weil theorem which is used to relate integral points of elliptic curves, with respect to a certain branch divisor, to rational points of a finite number of curves of genus $g \geq 2$, and we derive a bound for integral points on elliptic curve obtained from a general cover. In Section \ref{familleRS}, we give the general cubic morphism construction and its arithmetic models. In Section \ref{sec:boundTwists}, we control the number of relevant fibre classes arising from Chevalley-Weil descent. In Section \ref{boundMWRank}, we determine the rank contribution of the twisted Jacobians. We deduce the main theorems of this paper in Section \ref{sec:proofsMain}.

\subsection*{Acknowledgement}
This article is based on results obtained during my PhD. I am deeply grateful to my PhD supervisor, Marc Hindry, for his guidance, valuable advice, and many insightful discussions concerning the results presented in this paper.
I would also like to thank Ziyang Gao and Pascal Autissier, the referees of my PhD thesis, for their valuable comments on an earlier version of the relevant part of my thesis, which helped me significantly improve the arguments and strengthen some of the results presented here.

\section{Technical definitions and strategy of the proof}
\label{sec:strategy}

 In the first part of this subsection, we briefly recall basic notions of twists of varieties and morphisms. Useful references on topics related to cohomology and torsors used in this section are, for example, \cite{skorobogatov} and \cite{SerreCohomologieGaloisienne}.
In the second part, we give an overview of the proof strategy presented in this article.

\subsection{Notation and terminology}

\begin{itemize}
        \item $K$ is a number field and $\overline{K}$ is a fixed algebraic closure of $K$.
        \item $r_1$ (resp. $r_2$) denote the number of real embeddings (resp. pairs of complex embeddings) of $K$.
        \item $S$ will always denote a finite subset $M_K^\infty\subseteq S\subseteq M_K$. We write $R_S=\mathcal{O}_{K,S}$ and use both notations interchangeably.
        \item Throughout, a curve is smooth, projective and geometrically connected. A smooth model of a curve $C/K$ over $R_S$ means a smooth proper $R_S$-scheme $\mathcal C$ with generic fibre $C$. 
        \item If $\mathcal D$ is a divisor on such a model, we write $(C\setminus D)(\OKs)$ for $(\mathcal C\setminus\mathcal D)(R_S)$, with a slight abuse of notation since we omit the models over $\spec(\OKs)$ in the notation, as the chosen models will always be clear from the context.
         \item Throughout, notation such as $c(X_1, \dots, X_n)$ denotes a constant depending only on the parameters $X_1, \dots, X_n$.
        \item For $a, b \in \R$ and parameters $X_1, \dots, X_n$, we define the relation:
	       \begin{align*}
    		a \ll_{X_1, \dots, X_n} b \iff 
    			&\exists C_1(X_1, \dots, X_n) > 0 \quad a \leq C_1(X_1, \dots, X_n)b
        \end{align*} 
        \item For a nonzero integral ideal $\mathfrak a$, let $\omega_K(\mathfrak a)$ denote the number of prime ideals dividing $\mathfrak a$.
        \end{itemize}

\begin{definition}
Let $B$ be a scheme and $f:Y\longrightarrow X$ a $B$-morphism. A twist of $f$ is a $B$-morphism $f':Y'\longrightarrow X$ such there exists an  étale covering $B' \longrightarrow B$ and a $B'$-isomorphism $\phi: Y' \times_B B' \overset{\sim}{\longrightarrow} Y \times_B B'$ such that $f' = f \circ \phi$.
\end{definition}

If a finite étale $B$-group scheme $G$ acts on $Y$ over $X$, a $G$-torsor on $B$ gives such a twist by descent.

Moreover, if the morphism $f$ is unramified and Galois with finite Galois group $G$, then the twists of $f$ are parametrized by the set $\Het(B, G)$ (see, for example, \cite{Milne}).

\subsection{Arithmetic models of twists}
\label{TwistArithmetic}

Let $\mathcal G$ be a finite étale group scheme defined over $\spec(\OKs)$. Fix a class $[\chi] \in \Het(\operatorname(\mathcal O_{K, S}),\mathcal G)$, and let $\chi$ be a $1$-cocycle representing this class. This cocycle is equivalent to the data of a $\mathcal G$-torsor $\mathcal P \longrightarrow \spec(\bigO_{K, S})$. Let also $\mathcal X\longrightarrow \spec(\OKs)$ be a $\OKs$-scheme endowed with a left action of $\mathcal G$. 

    Recall that the twisted bundle $\mathcal P \times^{\mathcal G} \mathcal X$ is defined as the étale quotient of the fibre product $\mathcal P\times_{\spec(\OKs)} \mathcal X$ by the diagonal action:
        \[
    	(p,x)\cdot g := (p\cdot g,\; g^{-1}\cdot x)
    	\qquad g\in\mathcal G
    	\]
   This construction is compatible with base change, i.e every morphism $T\longrightarrow \spec(\OKs)$ induces a canonical $T$-isomorphism $(\mathcal P \times^{\mathcal G} \mathcal X)_T \;\simeq\; \mathcal P_T \times^{\mathcal G_T} \mathcal X_T$.
	In particular, if $K$ is the generic fibre of $\spec(\OKs)$, the generic fibre $\mathcal P\times^{\mathcal G} \mathcal X$ identifies with the twisted bundle $\mathcal P_K \times^{\mathcal G_K} \mathcal X_K$. 
    
    Recall that the inner form of $\mathcal G$ associated to the torsor $\mathcal P$ (or its class $\chi\in H^1(\spec(\OKs),\mathcal G)$) is defined by ${}^{\chi}\mathcal G := \mathcal P \times^{\mathcal G} \mathcal G$, with respect to the left conjugation action of $\mathcal{G}$ on itself. It is a finite étale group scheme over $\spec(\OKs)$, whose generic fibre is the usual inner form of $G$ obtained by twisting $G_K$ by the torsor $\mathcal P_K$.
	
	Moreover, if $\mathcal X$ is a finite étale $\mathcal G$-torsor defined over $\spec(\OKs)$, the fibre product $~^{\chi} \mathcal{X} := \mathcal P \times^{\mathcal G} \mathcal X$ defines a finite étale ${}^{\chi}\mathcal G$-torsor over $\spec(\OKs)$.

Suppose that $\mathcal X$ is the complement of a $\mathcal G$-stable divisor $\mathcal D$ in a smooth projective curve $\mathcal Z/R_S$, equipped with an action of $\mathcal G$ extending its action on $\mathcal X$. The same twisting construction gives $\mathcal ~^{\chi} \mathcal{Z}:=\mathcal P\times^{\mathcal G}\mathcal Z$ which contains $\mathcal ~^{\chi} \mathcal{X}=\mathcal P\times^{\mathcal G}\mathcal X$ as an open subscheme. Since $\mathcal P\to\spec(R_S)$ is a finite étale torsor, it becomes trivial after base change to $\mathcal P$, and hence, $\mathcal{~^{\chi}Z} \times_{R_S}\mathcal P \simeq \mathcal Z\times_{R_S}\mathcal P$.

Smoothness and properness descend under faithfully flat base change, while geometric connectedness of the fibres follows from the same isomorphism. Thus, $\mathcal ~^{\chi}\mathcal{Z}$ is a smooth proper curve over $R_S$. Consequently, its relative Jacobian $\Pic^0_{\mathcal ~^{\chi}\mathcal{Z}/R_S}$ is an abelian scheme whose generic fibre is $\Jac(~^{\chi}Z)$. In particular, $\Jac(~^{\chi}Z)$ has good reduction outside $S$.

\subsection{Discussion of the strategy}

Let $\pi:C\longrightarrow E$ be a degree $3$ cover of an elliptic curve by a genus $2$ curve, totally ramified over one rational point. We first construct its regular $S_3$-Galois closure $Z\longrightarrow E$ and smooth arithmetic models away from an explicit finite set of places. Chevalley-Weil descent theorem then lifts integral points to rational points on twists of $Z$. In the Legendre specialization, an explicit calculation bounds the number of fibre classes. Applying the uniform Mordell-Lang theorem for curves of  Dimitrov-Gao-Habegger and Kühne (see Theorem \ref{th:UML}), we bound the rational points on each twist in terms of the rank of the Mordell-Weil group of its Jacobian.
The rank calculation is the subject of Section \ref{boundMWRank}. If $P$ is the elliptic complement in $\Jac(C)$, the rank of a twist is exactly $r_E(K)+r_P(L)-r_P(K)$ for its cubic étale algebra $L$. Moreover, every twist admitting a genus $2$ quotient over $K$ gives the same cover $C\longrightarrow E$. This separates the original rank from the additional rank in cubic extensions. 
For a general elliptic curve, we use the result of Hindry–Silverman \cite{hindrysilverman} which asserts that Lang’s conjectures is true for elliptic curves $E/K$ whose Szpiro ratio satisfies $\sigma(E/K) \leq \frac{1}{\epsilon}$ for a fixed $\epsilon > 0$. We may therefore assume that $\sigma(E/K) > \frac{1}{\epsilon}$.
Combining the above computations, we deduce the main theorems of this paper (see Section \ref{sec:proofsMain}).

\section{Chevalley-Weil descent theorem for Galois covers}
\label{sec:ExplicitChevalleyWeil}

Let $\mathcal E/R_S$ and $\mathcal Z/R_S$ be smooth projective curves, let $\mathcal D\subset\mathcal E$ be a divisor, and suppose that a finite morphism $\Pi:\mathcal Z\longrightarrow\mathcal E$ restricts to a right $\mathcal G$-torsor $\mathcal V\longrightarrow\mathcal U$, where $\mathcal U=\mathcal E\setminus\mathcal D$ and $\mathcal V=\mathcal Z\setminus\Pi^{-1}(\mathcal D)$. Here $\mathcal G$ is finite étale over $R_S$, and its action extends to $\mathcal Z$. Put:
\[
\theta_{\Pi,S}= \operatorname{Im}\left(
\begin{array}{rcl}
\mathcal U(R_S) & \longrightarrow & H^1_{\mathrm{\acute et}}(R_S,\mathcal G)\\
P & \longmapsto & [P^*\mathcal V]
\end{array}
\right)
\]
For a class $\chi$ represented by $\mathcal P$, write $^{\chi}\mathcal V$ the twist of $V$ with respect of $\chi$ and let $^{\chi}\Pi$ denote its morphism to $\mathcal U$ (see Section \ref{sec:strategy}).

\begin{proposition}[Descent \textit{\`a la} Chevalley-Weil]
\label{ChevalleyWeilTheorem}
One has:
\[
\mathcal U(R_S)=\bigcup_{\chi\in\theta_{\Pi,S}}{}^{\chi}\Pi\bigl({}^{\chi}\mathcal V(R_S)\bigr)
\]
where the set $\theta_{\Pi,S}$ is finite. Moreover, each $^{\chi}\mathcal V$ extends to a smooth projective twist $^{\chi}\mathcal Z/R_S$.
\end{proposition}

\begin{proof}
		For $[\chi] \in \Het(\bigO_{K, S}, \mathcal G)$ and $P \in \mathcal{U}(\bigO_{K, S})$, we have the following commutative diagram:
		\[
		\begin{tikzcd}
			\Het(\mathcal{U}, \bigG) \arrow[d, "\cdot P"'] \arrow[r, "\cong"]
			& \Het(\mathcal{U}, ~^{\chi}\bigG) \arrow[d, "\cdot P"] \\
			\Het(\bigO_{K, S}, \bigG) \arrow[r, "\cong"]
			& \Het(\bigO_{K, S}, ~^{\chi}\bigG)
		\end{tikzcd}
		\]
		where $\cdot P$ denote the specialization in $P$ by pullback of cocycles.
		Now, as:
		\begin{align*}
			P \in ~^{\chi}\Pi \left(~^{\chi} \mathcal{V}(\bigO_{K, S}) \right) &\iff \text{The fibre of } P \text{ in } ~^{\chi} \mathcal{V} \text{ contains a } \bigO_{K, S}\text{-point} \\
			&\iff [~^{\chi} \mathcal{V}] \cdot P = [~^{\chi} \mathcal{V}_P] = 0 \in \Het(\bigO_{K, S}, ~^{\chi}\bigG) \\
			&\iff [\mathcal{V}] \cdot P = [\chi] \in \Het(\bigO_{K, S}, \bigG)
		\end{align*}
		then, it suffices to set $[\chi] = [\mathcal{V}] \cdot P$, which equals $[P^*{\mathcal{V}}]$ by definition.
		Thus, we obtain:
		$$ \mathcal{U}(\bigO_{K, S}) = \bigcup_{\chi \in 	\theta_{\Pi, S}} ~^{\chi}\Pi \left(~^{\chi}\mathcal{V}(\bigO_{K, S}) \right)$$
        The extension to $\mathcal Z$ follows by descent of its group action, as explained in Section \ref{sec:strategy}.
\end{proof}

\begin{lemma}[Landau-Siegel]
\label{lem:Landau-Siegel}
For a number field $L$ of degree $d$, there is a constant $c(d)>0$ such that:
\[
|\Cl(\mathcal O_L)|\leq c(d)|\Delta_{L/\Q}|^{1/2}(1+\log|\Delta_{L/\Q}|)^{d-1}
\]
In particular, the minimal number of generators of $\Cl(\mathcal O_L)$ is at most $c_1(d)(1+\log|\Delta_{L/\Q}|)$.
\end{lemma}

\begin{proof}
    This is a combination of the class number formula together with a bound for the residue of Dedekind zeta's function, provided, for instance, by Theorem 1 of \cite{Louboutin}. As $\Cl_{L}$ is a finite abelian group, the last assertion is a consequence of the structure theorem for finite abelian groups. 
\end{proof}

\begin{lemma}[Landau's bound, \cite{HardyWright}, p. 355]
\label{lem:LandauBound}
For every $a>1$ and $\epsilon>0$, there is a constant $C(K,a,\epsilon)>0$ such that every nonzero integral ideal $\mathfrak a$ of $K$ satisfies:
\[
a^{\omega_K(\mathfrak a)}\leq C(K,a,\epsilon)(N\mathfrak a)^\epsilon
\]
Moreover, $\omega_K(\mathfrak a)\ll_{[K:\Q]}1+ \frac{\log N\mathfrak a}{\log(2+\log N\mathfrak a)}$.
\end{lemma}

\begin{proof}
Since each rational prime has at most \([K:\mathbb Q]\) prime ideals of \(K\) lying above it, and every prime ideal dividing \(\mathfrak a\) lies above a rational prime dividing \(N_{K/\mathbb Q}(\mathfrak a)\), the assertions follow from the classical bound $\omega(n)\ll1+ \frac{\log n}{\log(2+\log n)}$, recalled in \cite{HardyWright}, and the fact that $\frac{\log n}{\log(2+\log n)}=o(\log n)$.
\end{proof}

The following uniform Mordell-Lang theorem for curves follows from the work of Dimitrov-Gao-Habegger (\cite{DGH}) and Kühne (\cite{kuhne}) (see also \cite{Gao21}). We recall its statement and give a short proof
using the more general theorem of Gao-Ge-Kühne (Theorem 1.1$'$, \cite{GGK}).

\begin{theorem}[Uniform Mordell-Lang theorem]
    \label{th:UML}
    Let $g \geq 2$. There exists a constant $c(g)>1$
    such that, for every number field $K$ and every
    smooth projective geometrically connected curve
    $C/K$ of genus $g$, one has
    \[
    \#C(K)\leq
    c(g)^{1+\operatorname{rk}\operatorname{Jac}(C)(K)}.
    \]
\end{theorem}

\begin{proof}
If $C(K)=\varnothing$, the assertion is immediate. Otherwise, choose
$P_0\in C(K)$, put $J=\operatorname{Jac}(C)$, and consider the embedding
$i:C\hookrightarrow J$ defined by $i(P)=[P-P_0]$.

Set $A=J_{\overline K}$ and $X=i(C_{\overline K})$. Let $\Theta$ be a
theta divisor on $A$ defining its canonical principal polarization,
and set $\mathcal L=\mathcal O_A(\Theta)$. By Poincaré's formula,
the numerical class of $X$ satisfies $[X]=\frac{[\Theta]^{g-1}}{(g-1)!}$. Since $\Theta$ defines a principal polarization, $(\Theta^g)=g!$.
Therefore:
\[
 \deg_{\mathcal L}(X)
 =\Theta\cdot X
 =\frac{(\Theta^g)}{(g-1)!}
 =g
\]
Moreover, \(X\) contains no positive-dimensional coset, since any such coset would necessarily coincide with \(X\), which is impossible as \(X\) has genus \(g\geq 2\).

Applying Theorem~1.1$'$ of \cite{GGK} with $\Gamma=J(K)\subseteq A(\overline K)$, we obtain:
\[
 \#C(K)
 =\#\bigl(X(\overline K)\cap J(K)\bigr)
 \leq c(g)^{1+\operatorname{rk}J(K)}
\]
\end{proof}

\begin{proposition}
\label{prop:boundGeneral}
In the setting of Proposition \ref{ChevalleyWeilTheorem}, suppose that the generic fibre $Z$ has genus $g\geq2$. There is a constant $c_g>1$, depending only on $g$, such that:
\[
\#\mathcal U(R_S)\leq\sum_{\chi\in\theta_{\Pi,S}}c_g^{1+\rk_{\Z}\Jac(^{\chi}Z)(K)}\leq|\theta_{\Pi,S}|c_g^{1+\max_{\chi\in\theta_{\Pi,S}}\rk_{\Z}\Jac(^{\chi}Z)(K)}
\]
where, by convention, the sum is taken to be zero if $\theta_{\Pi, S}$ is empty.
\end{proposition}

\begin{proof}
For each $\chi\in\theta_{\Pi,S}$, let ${}^{\chi}Z$ denote the generic
fibre of ${}^{\chi}\mathcal Z$. Applying the Chevalley-Weil descent
theorem (see Proposition \ref{ChevalleyWeilTheorem}) and using the equality
${}^{\chi}\mathcal Z(R_S)={}^{\chi}Z(K)$, which follows from the
properness of ${}^{\chi}\mathcal Z$ over $R_S$, we obtain the bound $\#\mathcal U(R_S) \leq \sum_{\chi \in \theta_{\Pi, S}}\#{}^{\chi}Z(K)$. Fix $\chi \in \theta_{\Pi, S}$. If ${}^{\chi}Z(K) \neq \emptyset$, we choose a rational point to embed $^{\chi}Z$ into its Jacobian, and we apply the uniform Mordell-Lang theorem for curves (see Theorem \ref{th:UML}), to obtain the bound $\#{}^{\chi}Z(K)\leq c_g^{1+\rk_{\Z}\Jac(^{\chi}Z)(K)}$. Summing over $\chi \in \theta_{\Pi, S}$ proves both bounds.
\end{proof}

    \section{Cubic covers of elliptic curves with a rational point of order two}
    \label{familleRS}
    \label{sec:cubic-covers}

In the first part of this section, we construct a degree $3$ morphism from a curve of genus $2$ to an elliptic curve with a non-trivial $K$-rational point of order $2$. The morphism is totally ramified above the origin and unramified elsewhere. We give explicit equations for the covering curves, describe their function fields, and determine the geometric Galois closure.
Then, we make explicit its arithmetic models, and we specialize the construction to the Legendre family of elliptic curves.

\medskip

We believe it is worthwhile to retain the details of the construction and explain how it is obtained. The resulting morphism is summarized in Proposition \ref{prop:general-cubic}. Specializing to the Legendre family of elliptic curves, we recover the morphism constructed by Rubinstein-Salzedo (\cite{RS}).

\subsection{Construction and arithmetic Galois closure}

\subsubsection{Construction of the morphism}

Let $E/K$ be an elliptic curve with a non-trivial $K$-rational point of order $2$. After a change of variables, we may assume that this point is $(0,0)\in E(K)$.

We first work in the opposite direction. Let $D:w^2=q(q^2+Aq+B)$, with $B(A^2-4B)\ne 0$, and set $T=(0,0)\in D(K)$. A direct computation shows that translation by $T$ is given by:
\[
\begin{aligned}
\tau_{D,T}:D&\longrightarrow D\\
(q,w)&\longmapsto (q,w)+T=\left(\frac{B}{q},-\frac{Bw}{q^2}\right)
\end{aligned}
\]
Set $E=D/\langle T\rangle$, and let $\phi:D\longrightarrow E=D/\langle T\rangle$ be the quotient isogeny of degree $2$.

To determine an affine equation for $E$, we seek non-constant functions invariant under $\tau_{D,T}$. Since $[2]T=0_D$, we have $\tau_{D,T}=\tau_{D,-T}$ and $\tau_{D,T}^2=\Id$. In particular:
\[
\begin{aligned}
\tau_{D,T}^*\left(q+\frac{B}{q}\right)&=q+\frac{B}{q}\\
\tau_{D,T}^*\left(w-\frac{Bw}{q^2}\right)&=w-\frac{Bw}{q^2}
\end{aligned}
\]
Set $X'=q+\frac{B}{q}$ and $Y=w\left(1-\frac{B}{q^2}\right)$. These functions are $\tau_{D,T}$-invariant and therefore belong to $K(E)$. Moreover, $X'=\frac{q^2+B}{q}$. Since $w^2=q(q^2+Aq+B)$, it is natural to replace $X'$ by the $\tau_{D,T}$-invariant function $X=q+A+\frac{B}{q}$. We obtain:
\[
E:Y^2=X\bigl[(X-A)^2-4B\bigr]
\]
We write $E_{A,B}:=E$. Thus, one has:
\[
E_{A,B}:Y^2=X\bigl[(X-A)^2-4B\bigr]=X^3-2AX^2+(A^2-4B)X
\]
together with a degree $2$ morphism:
\[
\phi:D\longrightarrow E_{A,B}
\]
Conversely, starting with an elliptic curve $E:y^2=x(x^2+ax+b)$, it suffices to set $A:=-\frac{a}{2}$ and $B:=\frac{a^2-4b}{16}$.

We next construct a degree $3$ morphism $\varphi:W\longrightarrow D$, ramified only above $\{0_D,T\}$, so that $\phi\circ\varphi:W\longrightarrow E$ has degree $6$ and is ramified only above $0_E$.

For this purpose, consider a function $f\in K(D)$ such that:
\[
\divi(f)=2(T)-2(0_D)
\]
and the degree $3$ extension of $K(D)$ defined by $z^3=f$. Necessarily, $f=cq$ for some $c\in K^\times$. We initially take $c=1$ and subsequently adjust this normalization. Thus, $z^3=q$. Composing with $\phi$ gives a degree $6$ morphism:
\[
\phi\circ\varphi:W\longrightarrow E
\]
ramified only above $0_E$.

We seek an involution $\tau$ of $W$ lifting the translation $\tau_{D,T}$, which exchanges the two points of $D$ above a given point of $E$. Equivalently, the following diagram should commute:
\[
\begin{tikzcd}
W \arrow[r,"\tau"] \arrow[d,"\varphi"'] & W \arrow[d,"\varphi"]\\
D \arrow[r,"\tau_{D,T}"'] & D
\end{tikzcd}
\]
The morphism $\phi\circ\varphi$ then factors through a degree $3$ morphism $\pi:C:=W/\langle\tau\rangle\longrightarrow E$. If $\tau$ is defined over $K$, so is $\pi$.

Since $q\circ\tau_{D,T}=\frac{B}{q}$, a lift to the extension $z^3=q$ must satisfy:
\[
z^3=q(Q)\quad\Longrightarrow\quad (z\circ\widetilde\tau)^3=q(Q+T)=\frac{B}{q(Q)}=\frac{B}{z^3}
\]
Fix \(\beta\in\overline K\) such that \(\beta^3=B\). Since $\tau_{D,T}^{*}(q)=\frac{B}{q}$, we can extend the action of \(\tau_{D,T}^{*}\) on \(K(\beta)(D)\) to the function field \(K(\beta)(W)=K(\beta)(D)(z)\), by setting:
\[
\widetilde{\tau}^{*}|_{K(\beta)(D)}=\tau_{D,T}^{*},
\qquad
\widetilde{\tau}^{*}(z)=\frac{\beta}{z}
\]
Indeed, $\left(\frac{\beta}{z}\right)^3=\frac{B}{q}=\tau_{D,T}^{*}(q)$, so this extension is well-defined. Moreover, \((\widetilde{\tau}^{*})^2=\mathrm{id}\), since \(\tau_{D,T}\) is an involution and $\widetilde{\tau}^{*}\left(\frac{\beta}{z}\right) =\frac{\beta}{\beta/z}=z$.
Thus, \(\widetilde{\tau}\) defines an involution of \(W\) over \(K(\beta)\) satisfying $\varphi\circ\widetilde{\tau}
=\tau_{D,T}\circ\varphi$.

There are two possible approaches:
\begin{itemize}
\item We may pass to the finite extension $K(\beta)/K$, over which this lift and the resulting quotient morphism are defined.
\item Alternatively, we may renormalize $f$. Indeed, let $c\in K^\times$ and $z^3=cq$, and seek a lift of the form $\tau_c^*(z)=\frac{k}{z}$. Compatibility with $\tau_{D,T}$ requires:
\[
\left(\frac{k}{z}\right)^3=c\frac{B}{q}\quad\Longleftrightarrow\quad k^3=c^2B
\]
We may therefore take $k=c=B$.
\end{itemize}
Henceforth, let $W$ be defined by $z^3=Bq$, and let $\tau:W\longrightarrow W$ be the involution lifting $\tau_{D,T}$ and satisfying $\tau^*(z)=\frac{B}{z}$. This yields a degree $3$ morphism $\pi:C\longrightarrow E$ defined over $K$ and ramified only above $0_E$.

Let $\zeta_3$ be a primitive cube root of unity and set $L=K(\zeta_3)$. Over $L$, the curve $W$ admits the automorphism:
\[
\sigma_W:W\xrightarrow{\sim}W
\]
determined by $\sigma_W^*(z)=\zeta_3z$ and acting trivially on $L(D)$. This is an automorphism of $\phi\circ\varphi$. Moreover, $\tau\circ\sigma_W=\sigma_W^{-1}\circ\tau$, and hence $\tau\circ\sigma_W\circ\tau=\sigma_W^{-1}$. The automorphisms $\tau$ and $\sigma_W$ have orders $2$ and $3$, respectively, and generate $\Aut_L(W/E)\simeq S_3$. Thus, $W_L\longrightarrow E_L$ is the Galois closure of $\pi_L:C_L\longrightarrow E_L$, and $\pi_L$ corresponds to the inclusion of the order $2$ subgroup $\langle\tau\rangle$ in $S_3$. In particular, $\pi$ is not Galois. The automorphism $\sigma_W$ does not descend to $C$, since it does not normalize $\langle\tau\rangle$. If $\zeta_3\notin K$, the extension $K(W)/K(E)$ itself is not Galois, and the Galois closure of $K(C)/K(E)$ is another $K$-form of $W$. In all cases, the geometric Galois group of $\pi$ is $S_3$.

\subsubsection{Explicit equations}

We now determine a smooth affine model of $C$ over $K$ and explicit formulas for $\pi:C\longrightarrow E$. Recall that $C=W/\langle\tau\rangle$. Set $U=z+\frac{B}{z}$, which is $\tau$-invariant since $\tau$ exchanges $z$ and $\frac{B}{z}$. Moreover, $z\frac{B}{z}=B$, so $z$ is a root of $Z^2-\left(z+\frac{B}{z}\right)Z+B=Z^2-UZ+B$. Thus, $U$ determines the unordered pair $\left\{z,\frac{B}{z}\right\}$, and:
\[
K(z)^{\left(z\mapsto\frac{B}{z}\right)}=K(U)
\]
Since $z^3=Bq$, we have $U^3=z^3+3BU+\left(\frac{B}{z}\right)^3$, whence $U^3-3BU=B\left(q+\frac{B}{q}\right)=B(X-A)$. Thus, $U^3-3BU-B(X-A)=0$, and we obtain:
\[
X=\frac{U^3-3BU+AB}{B}
\]
It remains to find a second invariant generating $K(C)$ over $K(U)$. Substituting $q=\frac{z^3}{B}$ into $w^2=q(q^2+Aq+B)$ gives:
\[
\left(\frac{B^2w}{z}\right)^2=Bz(z^6+ABz^3+B^3)
\]
Set $h:=\frac{B^2w}{z}$. Then:
\[
W:h^2=Bz(z^6+ABz^3+B^3)
\]
This is a smooth affine model of the hyperelliptic curve $W$. Since:
    \[
    \begin{tikzcd}
    W \arrow[r,"\tau"] \arrow[d,"\varphi"'] & W \arrow[d,"\varphi"]\\
    D \arrow[r,"\tau_{D,T}"'] & D
    \end{tikzcd}
    \]
one has $\tau^*(w) = \frac{-Bw}{q^2}$, $\tau^*(z) = \frac{B}{z}$ and $q = \frac{z^3}{B}$, hence $\tau^*(h)  =  \frac{B^2h}{z^4}$. Thus, the action on the function field is given by:
\[
\tau^*(z,h)=\left(\frac{B}{z},-\frac{B^2h}{z^4}\right)
\]
Since $\tau$ is an involution, one has $h - \frac{B^2h}{z^4} \in K(W)^{\langle \tau \rangle}$. Moreover, $h-\frac{B^2h}{z^4} = \frac{h}{z^2}\left(z-\frac{B}{z}\right)\left(z+\frac{B}{z} \right)$ and $z+\frac{B}{z} \in K(W)^{\langle \tau \rangle}$. Thus, the function:
\[
V:=\frac{h}{z^2}\left(z-\frac{B}{z}\right)
\]
is $\tau$-invariant, so $V\in K(C)=K(W)^{\langle\tau\rangle}$. We also have:
\begin{align*}
&\left(z-\frac{B}{z}\right)^2=U^2-4B\\
&\left(\frac{h}{z^2}\right)^2=B(U^3-3BU+AB)
\end{align*}
and hence $V^2=(U^2-4B)B(U^3-3BU+AB)$. Since $z^2-Uz+B=0$ and $h=\frac{Vz^3}{z^2-B}$, we have $[K(W):K(U,V)]\leq 2$. On the other hand, $K(U,V)\subseteq K(C)$ and $[K(W):K(C)]=2$, so $K(C)=K(U,V)$. Thus, a smooth affine model of $C$ over $K$ is:
\[
C:V^2=(U^2-4B)B(U^3-3BU+AB)
\]
We have already obtained $X=\frac{U^3-3BU+AB}{B}$. Moreover, $w=\frac{hz}{B^2}$. Substituting into $Y=w\left(1-\frac{B}{q^2}\right)$ gives:
\[
Y=\frac{V(U^2-B)}{B^2}
\]
Consequently, the morphism $\pi$ is given by:
\[
\begin{aligned}
\pi:C&\longrightarrow E\\
(u,v)&\longmapsto\left(\frac{u^3-3Bu+AB}{B},\frac{v(u^2-B)}{B^2}\right)
\end{aligned}
\]

\subsubsection{Genus and ramification}
\label{subsubsec:genusRamification}

The univariate polynomials defining the affine models of $C$ and $W$ are squarefree when $B(A^2-4B)\neq 0$. The corresponding smooth projective curves therefore satisfy the following:
\begin{itemize}
\item $C$ is a hyperelliptic curve of genus $2$,
\item $W$ is a hyperelliptic curve of genus $3$.
\end{itemize}
Alternatively, these genera can be computed using the Riemann-Hurwitz formula. Since $z^3=Bq$ and $v_T(Bq)=2$, the function $Bq$ is not a cube even in $\overline K(D)$, as $\gcd(2,3)=1$. Thus, $\varphi:W\longrightarrow D$ is a geometrically connected cover of degree $3$. It is totally ramified above $T$ and $0_D$ and unramified elsewhere. Since $D\longrightarrow E$ is étale and $g(D)=1$, the Riemann-Hurwitz formula gives $g(W)=3$. Furthermore, $\tau$ acts on $W$ without fixed points since if $Q\in W(\overline K)$ were fixed by $\tau$, then $\varphi(Q)=\varphi(\tau(Q))=\tau_{D,T}(\varphi(Q))=\varphi(Q)+T$, contradicting $T\ne 0_D$. Consequently, $W\longrightarrow C$ is an étale morphism of degree $2$, and the Riemann-Hurwitz formula gives $g(C)=2$.

Finally, a direct computation gives $\pi^*\left(\frac{dX}{Y}\right)=3B\frac{dU}{V}$, and $\divi\left(B\frac{dU}{V}\right)=2(\infty)$, where $\infty$ is the unique point at infinity of $C$. Moreover, since $\pi$ is a morphism between smooth projective curves and $\frac{dX}{Y}$ is a regular differential on $E$,
it follows that $\frac{dU}{V}$ is a regular differential on $C$. The Riemann-Hurwitz formula for canonical divisors therefore shows that $\pi$ is ramified only at $\infty$.

The two points of $W$ above $0_E$, each with ramification index $3$, are exchanged by $\tau$. It follows that the degree $3$ morphism $\pi:C\longrightarrow E$ is totally ramified above $0_E$, with $\pi^{-1}(0_E)=\{\infty\}$ and $\infty\in C(K)$, and is unramified elsewhere.

We summarize the result in the following proposition. 

\begin{proposition}
\label{prop:general-cubic}
Let $C_{A,B}$ be the smooth projective curve with affine equation $V^2=B(U^2-4B)(U^3-3BU+AB)$ and consider the elliptic curve $E_{A,B}:Y^2=X((X-A)^2-4B)$. Then $g(C_{A,B})=2$, and the following formulas define a degree $3$ morphism, totally ramified above $0_{E_{A,B}}$ and unramified elsewhere:
\[
\pi_{A,B}:C_{A,B}\longrightarrow E_{A,B},\qquad (U,V)\longmapsto\left(\frac{U^3-3BU+AB}{B},\frac{V(U^2-B)}{B^2}\right)
\]
The unique point of $C_{A,B}$ above $0_{E_{A,B}}$ is its $K$-rational point at infinity.
\end{proposition}

\begin{remark}
    Notice that an elliptic curve $E/K$ defined by $y^2=x(x^2+ax+b)$, with $a, b \in K$ and $b(a^2-4b)\neq0$ is of the form $E_{A, B}$ with $A=-\frac{a}{2}$ and $B=\frac{a^2-4b}{16}$.
\end{remark}

\begin{lemma}
\label{lem:general-Galois-S3}
The arithmetic and geometric Galois groups of $\pi_{A,B}$ are both $S_3$. If $Z_{A,B}$ denotes its Galois closure over $K$, then:
\[
K(Z_{A,B})=K(C_{A,B})(\sqrt{-3X})=K(C_{A,B})\left(\sqrt{-3((X-A)^2-4B)}\right)
\]
The morphism $Z_{A,B}\longrightarrow C_{A,B}$ is geometrically étale of degree $2$, $g(Z_{A,B})=3$, and $Z_{A,B}\longrightarrow E_{A,B}$ is branched only above $0_{E_{A,B}}$.
\end{lemma}

\begin{proof}
We retain the notation introduced at the beginning of this section in the construction of the morphism.
The element $U$ satisfies $F(U) = 0$, where $F(T)=T^3-3BT-B(X-A)\in K(E_{A,B})[T]$. If $F$ had a root in $\overline K(E_{A,B})$, its valuation at $0_{E_{A,B}}$ would be negative and would satisfy $3v(U)=-2$, which is impossible. Hence $F$ is geometrically irreducible. Since $V=\frac{B^2Y}{U^2-B}$, it is the minimal polynomial defining $K(C_{A,B})/K(E_{A,B})$.

Its discriminant is $-27B^2((X-A)^2-4B)$, whose squareclass is $-3X$, because $Y^2=X((X-A)^2-4B)$. The function $X$ has divisor $2(T_{E_{A, B}})-2(0_E)$, where $T_{E_{A, B}}=(0,0)\neq0_{E_{A, B}}$. It cannot be a square over $\overline K(E_{A,B})$. Indeed, otherwise a square root would have divisor $(T_{E_{A, B}})-(0_{E_{A, B}})$, contradicting the fact that $T_{E_{A, B}} \neq O_{E_{A, B}}$. Therefore the discriminant is not a square, even geometrically. The standard description of the splitting field of an irreducible cubic proves both assertions about the Galois group and the formulas stated in the lemma.

Let $D'\longrightarrow E_{A,B}$ be the normalization in $K(E_{A,B})(\sqrt{-3X})$. Since the divisor of $X$ is even and $\car(K)=0$, this is a geometrically connected étale cover of degree $2$. It remains connected after pullback to $C_{A,B}$, since otherwise the degree $3$ extension of function field $K(C_{A, B})/K({E_{A, B}})$ would contain a quadratic extension of $K({E_{A, B}})$. Thus $Z_{A,B}=C_{A,B}\times_{E_{A,B}}D'$ is smooth and connected, and its projection to $C_{A,B}$ is étale of degree $2$. Riemann-Hurwitz gives $g(Z_{A,B})=3$, and the asserted branch locus follows from Proposition \ref{prop:general-cubic}.
\end{proof}

\begin{remark}
The curve $W$ used in the construction must be distinguished from $Z_{A,B}$ over $K$. Their quadratic function fields are:
\[
K(W)=K(C_{A,B})(\sqrt{X}),\qquad K(Z_{A,B})=K(C_{A,B})(\sqrt{-3X})
\] 
Thus the two double covers of $C_{A,B}$ become isomorphic over $K(\zeta_3)$, and $W_{K(\zeta_3)}\longrightarrow(E_{A,B})_{K(\zeta_3)}$ is the geometric Galois closure. If $\zeta_3\notin K$, the cover $W\longrightarrow E_{A,B}$ is not Galois over $K$. Nevertheless, the arithmetic Galois closure $Z_{A,B}$ has constant Galois group $S_3$ over $K$.
\end{remark}

\begin{proposition}
\label{prop:explicitComplementRank}
For the general cubic construction with $E:Y^2=X((X-A)^2-4B)$, the complementary elliptic curve $P=\ker(\pi_*:\Jac(C)\longrightarrow E)^0$ is $K$-isogenous to:
\[
Q_{A,B}:\quad y^2=-3B(u^3-3Bu+AB)
\]
\end{proposition}

\begin{proof}
Put $\Phi(T)=T^3-3BT+AB$, and recall that $B(A^2-4B)\neq0$. We first compute an elliptic quotient of $W$ and then identify the corresponding quotient of the arithmetic Galois closure $Z$.

On $W:h^2=Bz(z^6+ABz^3+B^3)$, the hyperelliptic involution is $\iota(z,h)=(z,-h)$, and the involution defining $C=W/\langle\tau\rangle$ is $\tau (z,h)= \left(\frac{B}{z},\frac{-B^2h}{z^4} \right)$. Direct computation gives $\iota^2=\tau^2=\operatorname{id}$ and $\iota\tau=\tau\iota$. Thus $\rho:=\iota\tau$ is an involution, given by:
\[
\rho(z,h)=\left(\frac Bz,\frac{B^2h}{z^4}\right)
\]
The functions $U=z+B/z$ and $H=h/z^2$ are invariant under $\rho$, since:
\[
\rho^*(U)=\frac Bz+z=U,\qquad \rho^*(H)=\frac{B^2h/z^4}{(B/z)^2}=H
\]
Moreover, the identity $\left(z+\frac{B}{z} \right)^3=z^3+ \frac{B^3}{z^3}+3B \left(z+\frac{B}{z} \right)$ gives:
\[
H^2=\frac{h^2}{z^4}= B\left(z^3+AB+\frac{B^3}{z^3}\right)= B\Phi(U)
\]
Conversely, $z^2-Uz+B=0$ and $h=Hz^2$, so $[K(W):K(U,H)]\leq2$. Since $\rho$ is nontrivial and fixes $U$ and $H$, this degree is exactly $2$. Hence $K(W)^{\langle\rho\rangle}=K(U,H)$, and the smooth projective curve:
\[
Q_0:\quad H^2=B\Phi(U)
\]
is the quotient $W/\langle\rho\rangle$. The discriminant of $\Phi$ is $-27B^2(A^2-4B)\neq0$, so $Q_0$ is an elliptic curve with its point at infinity as origin. The involution $\tau$ induces $(U,H)\mapsto(U,-H)$ on $Q_0$, which is its inversion map.

We now compute the corresponding quotient of $Z$ explicitly. Recall from the construction that the coordinates of $C=W/\langle\tau\rangle$ are $U$ and $V=H \left(z-\frac{B}{z} \right)$, and satisfy:
\[
V^2=B(U^2-4B)\Phi(U),\qquad X=\frac{\Phi(U)}B
\]
In particular, $H^2=B^2X$, and $\tau(H)=-H$. Therefore:
\[
K(W)=K(C)\left(\frac{H}{B} \right)=K(C)(\sqrt X)
\]
On the other hand, the description of the arithmetic Galois closure gives $K(Z)=K(C)(\sqrt{-3X})$. If $y=B\sqrt{-3X}$, then:
\[
K(Z)=K(U,V,y),\qquad V^2=B(U^2-4B)\Phi(U),\qquad y^2=-3B\Phi(U)
\]

For clarity, we now make the twisting assertion explicit. Choose $\alpha$ with $\alpha^2=-3$ and put $L=K(\alpha)$. Over $L$, the assignments:
\[
u=z+\frac Bz,\qquad
V=\frac h{z^2}\left(z-\frac Bz\right),\qquad
y=\alpha\frac h{z^2}
\]
define an isomorphism $\psi:W_L\longrightarrow Z_L$. Indeed, on function fields its inverse is given by:
\[
z=\frac12\left(U+\frac{\alpha V}{y}\right),\qquad
h=\frac y\alpha z^2
\]
If $L\neq K$ and $\gamma$ is the nontrivial element of $\operatorname{Gal}(L/K)$, then, denoting ${}^\gamma\psi$ the Galois conjugate of $\psi$  defined by ${}^\gamma\psi(P) :=\gamma\!\left(\psi(\gamma^{-1}P)\right)$, one has $^{^\gamma}\psi=\psi\circ\tau$ since conjugation changes $\alpha$ to $-\alpha$, while $\tau$ fixes $U,V$ and changes $H$ to $-H$. Thus $Z$ is the twist of $W$ by the quadratic character of $L/K$ through $\tau$. If $L=K$, this twist is trivial.

The formulas:
\[
\tau_Z(U,V,y)=(U,V,-y),\qquad
\iota_Z(U,V,y)=(U,-V,-y)
\]
define involutions of $Z$ over $K$. Under $\psi$, they correspond respectively to $\tau$ and $\iota$. In particular, $\iota_Z$ is the hyperelliptic involution of $Z$, and $\tau_Z$ generates the group of the double cover $p:Z\longrightarrow C$. Their product $\rho_Z=\iota_Z\tau_Z$ is:
\[
\rho_Z(U,V,y)=(U,-V,y)
\]
Consequently, $K(U,y)\subseteq K(Z)^{\langle\rho_Z\rangle}$. Since $V$ satisfies a quadratic equation over $K(U,y)$ and $\rho_Z$ is nontrivial, this inclusion is an equality. Hence:
\[
Z/\langle\rho_Z\rangle\simeq_K Q_{A,B},
\qquad
Q_{A,B}:\quad y^2=-3B\Phi(U)
\]
Equivalently, the quotient is the quadratic twist by $-3$ of $Q_0$, with the isomorphism over $L$ given by $(U,H)\mapsto(U,\alpha H)$.

It remains to prove that this quotient is $K$-isogenous to $P$. Put $J=\Jac(Z)$, let $f=\pi\circ p:Z\longrightarrow E$, and set $A_0=\ker(f_*:J\longrightarrow E)^0$. We denote an automorphism of $Z$ and its induced automorphism of $J$ by pushforward by the same symbol.

Let $a=p^*|_P:P\hooklongrightarrow J$. The identity $p_*p^*=[2]$ shows that $a$ has finite kernel, so it is nonzero. Since $P=\ker(\pi_*)^0$, we also have:
\[
f_*a=\pi_*p_*p^*|_P=[2]\pi_*|_P=0
\]
Thus $a(P)\subseteq A_0$. Moreover, $\tau_Za=a$, because $p\circ\tau_Z=p$.

Choose $\sigma\in\operatorname{Aut}_E(Z)$ of order $3$, and put $D'=Z/\langle\sigma\rangle$. We claim that the induced degree $2$ morphism $\beta:D'\longrightarrow E$ is unramified. Indeed, $K(E)(\sqrt{-3X})$ is a quadratic subfield of $K(Z)/K(E)$, and an automorphism of order $3$ acts trivially on a quadratic extension. Since both fields have degree $2$ over $K(E)$, we obtain:
\[
K(D')=K(Z)^{\langle\sigma\rangle}=K(E)(\sqrt{-3X})
\]
By the same argument as in the proof of Lemma \ref{lem:general-Galois-S3}, the element $-3X$ is not a square in $K(E)$. Thus, Riemann-Hurwitz gives $g(D')=1$.

Let $q:Z\longrightarrow D'$ be the quotient map, so that $f=\beta\circ q$. Since $\beta_*\beta^*=[2]$ and both $E$ and $\Jac(D')$ have dimension $1$, the homomorphism $\beta^*:E\longrightarrow\Jac(D')$ is an isogeny. Consequently:
\[
q^*\Jac(D')=q^*\beta^*E=f^*E
\]
The pullback and norm identities for the quotient by $\langle\sigma\rangle$ give:
\[
1+\sigma+\sigma^2=q^*q_*
\]
Thus the image of $1+\sigma+\sigma^2$ is contained in $f^*E$. This endomorphism preserves $A_0$, because $f_*\sigma=f_*$. Its image on $A_0$ is therefore contained in $A_0\cap f^*E$, which is finite since $f_*f^*=[6]$. Since the image of the connected abelian variety $A_0$ is connected, this proves $(1+\sigma+\sigma^2)|_{A_0}=0$.
Using $\sigma^3=1$, we deduce:
\[
(\sigma-\sigma^{-1})^2|_{A_0}
=(\sigma+\sigma^2-2)|_{A_0}
=[-3]_{A_0}
\]
In particular, $\sigma-\sigma^{-1}$ has finite kernel on $A_0$. Since $a(P)$ is an elliptic subvariety of $A_0$, the homomorphism $b:=(\sigma-\sigma^{-1})a:P\longrightarrow J$ is nonzero.

The involution $\tau_Z$ is a transposition in the Galois group $S_3$, so $\tau_Z\sigma\tau_Z=\sigma^{-1}$. Together with $\tau_Za=a$, this gives:
\[
\tau_Zb
=\tau_Z(\sigma-\sigma^{-1})a
=(\sigma^{-1}-\sigma)\tau_Za
=-b
\]
As the hyperelliptic involution $\iota_Z$ acts as $[-1]$ on $J$, it yields:
\[
\rho_Zb=\iota_Z\tau_Zb=b
\]
Thus $b(P)$ is contained in $(J^{\rho_Z})^0$.

Finally, let $p_\rho:Z\longrightarrow Z/\langle\rho_Z\rangle\simeq_K Q_{A,B}$ be the quotient map. The identities:
\[
p_{\rho,*}p_\rho^*=[2],\qquad
p_\rho^*p_{\rho,*}=1+\rho_Z
\]
show that $p_\rho^*\Jac(Q_{A,B})=(J^{\rho_Z})^0$.
Indeed, the image of $p_\rho^*$ is connected and fixed by $\rho_Z$, while multiplication by $2$ on $(J^{\rho_Z})^0$ factors through this image and is surjective. Since $Q_{A,B}$ has genus $1$, this fixed subvariety has dimension $1$. The nonzero homomorphism $b$ therefore has image equal to $p_\rho^*\Jac(Q_{A,B})$. Both $b$ and $p_\rho^*$ have finite kernel onto this common elliptic image, and all these homomorphisms are defined over $K$. Hence:
\[
P\sim_K\Jac(Q_{A,B})\simeq_K Q_{A,B}
\]
as required.
\end{proof}

\subsection{Arithmetic models by an étale quadratic pullback}
\label{sec:modele_lisse_cloture_galoisienne}

\begin{proposition}
\label{prop:general-arithmetic-models}
Assume that $A,B\in R_S$ and $6B(A^2-4B)\in R_S^\times$. Then $C_{A,B}$ and $E_{A,B}$ admit smooth projective models $\mathcal C_{A,B}$ and $\mathcal E_{A,B}$ over $R_S$, and $\pi_{A,B}$ extends to a finite morphism $\Pi_{A,B}:\mathcal C_{A,B}\longrightarrow\mathcal E_{A,B}$ of degree $3$. The normalization $\mathcal Z_{A,B}$ of $\mathcal E_{A,B}$ in $K(Z_{A,B})$ is smooth and projective over $R_S$. The induced degree $6$ morphism $\mathcal Z_{A,B}\longrightarrow\mathcal E_{A,B}$ is a torsor under the constant group scheme $S_3$ after removing the zero section $\mathcal{O}_{\E_{A, B}}$ and its inverse image, and the action of $S_3$ extends to $\mathcal Z_{A,B}$
\end{proposition}

\begin{proof}
The discriminants of the Weierstrass equation $Y^2=X\big[(X-A)^2-4B \big]$ defining $E_{A,B}$ and of the degree $5$ polynomial defining $C_{A,B}$ are, respectively:
\begin{align*}
&\Delta(E_{A,B})=2^8B(A^2-4B)^2 \\
&\disc_U\bigl(B(U^2-4B)(U^3-3BU+AB)\bigr)=-2^4 3^3B^{15}(A^2-4B)^3
\end{align*}
Both are units in $R_S$. The Weierstrass model of $E_{A,B}$ and the standard two-chart hyperelliptic model of $C_{A,B}$ are therefore smooth and projective over $R_S$. For completeness, the second chart of the latter is obtained by setting $s=U^{-1}$ and $w=\frac{V}{U^3}$, and its equation is $w^2=Bs(1-4Bs^2)(1-3Bs^2+ABs^3)$. At $s=w=0$, its derivative with respect to $s$ is $-B\in R_S^\times$.

The formulas for $\Pi_{A,B}$ are regular on the affine chart. Near infinity, the affine coordinates $\frac{X}{Y}$ and $\frac{1}{Y}$ of the target chart containing $0_{E_{A, B}}$ are given by:
\[
\frac{X}{Y}=\frac{Bs^2(1-3Bs^2+ABs^3)}{w(1-Bs^2)},\qquad \frac1Y=\frac{B^2s^5}{w(1-Bs^2)}
\]
These are regular near $s=w=0$, since the equation of $C_{(A, B)}$ gives $s/w=w/[B(1-4Bs^2)(1-3Bs^2+ABs^3)]$. Hence the formulas extend to a morphism of the projective models. On every geometric fibre, the pullback of $X$ has a unique pole of order $6$, whereas, on the elliptic curve, $X$ has a pole of order $2$. Consequently the fibre morphism is non-constant of degree $3$. The morphism is proper with finite fibres, and therefore finite. The differential calculation in the paragraph \ref{subsubsec:genusRamification} remains valid in every residue characteristic, since $6B$ is invertible. It follows that \(\Pi_{(A, B)}\) is étale away from the section at infinity \(\mathcal P_\infty\). Since \(\Pi^{-1}(\mathcal O_{\E_{A, B}})\) is supported on \(\mathcal P_\infty\), the induced morphism \(\mathcal C_{A, B}\setminus\mathcal P_\infty\to\mathcal E_{A, B}\setminus\mathcal O_{\E_{A, B}}\) is finite étale.

Let $\mathcal T_{\E_{A, B}}=(0,0)\in\mathcal E_{A,B}(R_S)$. The images of the sections $\mathcal T_{\E_{A, B}}$ and $\mathcal{O}_{\E_{A, B}}$ are disjoint, and the divisor of $X$ on $\mathcal E_{A,B}$ is $2 (\mathcal T_{\E_{A, B}})-2(\mathcal O_{\E_{A, B}})$. Indeed, this equality holds on the generic fibre and it has no additional vertical component because $X$ is regular and non-zero at the generic point of every special fibre. Let $\mathcal D'\longrightarrow\mathcal E_{A,B}$ be the quadratic cover obtained by adjoining $\frac{\sqrt{-3X}}{g}$, where $g$ is locally defining the divisor $(\mathcal T_{\E_{A, B}})- (\mathcal O_{\E_{A, B}})$. More explicitly, the corresponding algebra is $\mathcal O[Z]/ \left(Z^2+3\frac{X}{g^2} \right)$, where $\mathcal O$ is a local ring of $\mathcal E_{A,B}$ at a point where $g$ is a local equation for this divisor. Since $\frac{X}{g^2}$ and $6$ are units, this algebra is finite étale of rank $2$. These algebras glue, and give the normalization of $\mathcal E_{A,B}$ in $K(E_{A,B})(\sqrt{-3X})$.

Set $\mathcal Z=\mathcal C_{A,B}\times_{\mathcal E_{A,B}}\mathcal D'$. Its projection to $\mathcal C_{A,B}$ is finite étale, so $\mathcal Z$ is smooth and projective over $R_S$. Its generic fibre has function field $K(Z_{A,B})$ by Lemma \ref{lem:general-Galois-S3}. Moreover, the same odd-degree argument as in the proof of Lemma \ref{lem:general-Galois-S3} on every geometric fibre shows that those fibres are connected. Thus $\mathcal Z$ is integral and normal. Since it is finite over $\mathcal E_{A,B}$, it is precisely the normalization $\mathcal Z_{A,B}$.

We check that element of $\Gal(K(Z_{A,B})/K(E_{A,B}))=S_3$ preserves the integral closure of every affine coordinate ring of $\mathcal E_{A,B}$, and therefore extends to $\mathcal Z_{A,B}$. Moreover, we have seen that the induced morphism \(\mathcal C_{A,B}\setminus\mathcal P_\infty\to\mathcal E_{A,B}\setminus\mathcal O_{\E_{A,B}}\) is finite étale of degree $6$. Thus, the canonical map $S_3\times\mathcal Z_{A,B}\longrightarrow\mathcal Z_{A,B}\times_{\mathcal E_{A,B}}\mathcal Z_{A,B}$, restricted over the open subset $E_{A,B}\setminus\mathcal O_{\E_{A,B}}$, is an isomorphism on the generic fibre. Both sides are finite étale and $\mathcal Z_{A,B} \longrightarrow \E_{A, B}$ is normal, so it is an isomorphism everywhere on that open subset. This proves the torsor assertion.
\end{proof}

\subsection{Specialization to the Legendre family}

\begin{notation}
Let $U=\Pj^1\setminus\{\infty,0,1\}$. For $t\in U(K)$, let $E_t:Y^2=X(X+1)(X+t)$.
\end{notation}

We now specialize the preceding construction to the case $A=t-\frac{1}{2}$ and $B=\frac{1}{16}$.

\begin{proposition}
\label{prop:constantBLegendreCover}
For $t\in K\setminus\{0,1\}$, let $C_t$ be the smooth projective curve with affine equation:
\[
C_t:\quad v^2=(u^2-4)(u^3-3u+4t-2).
\]
Then $C_t$ has genus $2$, and the following formulas extend to a degree $3$ morphism, totally ramified above the point at infinity of $E_t$ and unramified elsewhere:
\[
\pi_t:C_t \longrightarrow E_t,\qquad
(u,v)\longmapsto\left(\frac{u^3-3u-2}{4},\frac{v(u^2-1)}8\right)
\]
Its complementary elliptic curve is $K$-isogenous to $Q_t:Y^2=X^3-27X+54(1-2t)$. In particular, $j(Q_t)=\frac{-432}{t(t-1)}$.
\end{proposition}

\begin{proof}
Apply the general construction (see Proposition \ref{prop:general-cubic}) with $A=t-\frac{1}{2}$, $B=\frac{1}{16}$, and $X=x+t$. In the general genus $2$ equation put $u=4U$ and $v=128V$. These substitutions yield the stated equation of the curve and the corresponding morphism.
\end{proof}

\section{Bounds for the fibre classes arising from Chevalley-Weil descent}
\label{sec:boundTwists}

Let $E_{A,B}:Y^2=X((X-A)^2-4B)$, with $B(A^2-4B)\ne0$, and let $C_{A,B}\longrightarrow E_{A,B}$ be the general cubic cover (see Section \ref{sec:cubic-covers}). Let $D:w^2=q(q^2+Aq+B)$ and let $\varphi:D\longrightarrow E_{A,B}$ be the degree $2$ isogeny given by $X=q+A+\frac{B}{q}$ and $Y=w \left(1-\frac{B}{q^2} \right)$. Denote its connecting homomorphism by $\delta_\varphi:E_{A,B}(K)\longrightarrow H^1(K,\mathbf Z/2\mathbf Z)$. We identify its values with quadratic étale $K$-algebras, including $K\times K$.

For a finite set $T$ of places of $K$ containing all archimedean places
and a quadratic étale $K$-algebra $F$, let $T_F$ denote the set of
places lying above $T$ in each field factor of $F$, and let
$\mathcal O_{F,T_F}^{\times}$ denote the product of the corresponding
groups of $T_F$-units. We put:
\[
U^1_{F,T}=\ker\left(N_{F/K}:\mathcal O_{F,T_F}^{\times}\longrightarrow\mathcal O_{K,T}^{\times}\right),\qquad
\epsilon(F,T)=\dim_{\mathbf F_3}\bigl(U^1_{F,T}/(U^1_{F,T})^3\bigr)
\]
If $F$ is a field, Dirichlet's theorem gives $\epsilon(F,T)\leq|T_F|-|T|+1\leq|T|+1$. Indeed, the norm image has finite index in $\mathcal O_{K,T}^{\times}$ because it contains all squares, and the $3$-primary torsion of $F^{\times}$ is cyclic. If $F=K\times K$, then $U^1_{F,T}\simeq\mathcal O_{K,T}^{\times}$ and $\epsilon(F,T)\leq|T|$.

\begin{proposition}
\label{prop:unitfibreCount}
Let $S$ contain the archimedean places and put $T=S\cup\{v\nmid\infty:v(B)\ne0\}$. Let $\mathcal I$ be any subset of the affine points $R=(X,Y)\in E_{A,B}(K)$ satisfying $X-A\in\mathcal O_{K,S}$. Let $\mathscr F$ be the set of quadratic étale algebras occurring in $\delta_\varphi(\mathcal I)$. Let $\Theta^{\mathrm{irr}}(\mathcal I)$ be the set of irreducible cubic étale fibres of $C_{A,B}\longrightarrow E_{A,B}$ above these points, considered up to $K$-isomorphism. Then:
\[
|\Theta^{\mathrm{irr}}(\mathcal I)|\leq
\frac12\sum_{F\in\mathscr F}\bigl(3^{\epsilon(F,T)}-1\bigr)
\leq2^{r+e-1}\bigl(3^{|T|+1}-1\bigr)
\]
where $r=\rk E_{A,B}(K)$ and $e=\dim_{\mathbf F_2}E_{A,B}(K)[2]$. The number of all cubic fibre classes is at most $2+\frac12\sum_{F\in\mathscr F}(3^{\epsilon(F,T)}-1)$.
\end{proposition}

\begin{proof}
First, suppose that $(X-A)^2\ne4B$. On the degree $2$ fibre above $R$, the coordinate $q$ satisfies:
\[
q^2-(X-A)q+B=0,\qquad N_{F/K}(q)=B
\]
where $F=\delta_\varphi(R)$. Moreover, $q$ and its conjugate are $T_F$-units since the polynomial is monic with $T$-integral coefficients and constant term a $T$-unit. Thus $\eta=q^2/B$ belongs to $U^1_{F,T}$. Interchanging the two roots replaces $\eta$ by $\eta^{-1}$.

Recall that we choose $z$ with $z^3=Bq$. Choose a primitive cube root of unity $\zeta$. The three coordinates in the cubic fibre are:
\[
U_i=\zeta^i z+\frac{B}{\zeta^i z}, \quad i \in \{0,1,2 \}
\]
and $U_i$ verify $U_i^3-3BU_i=B(X-A)$ (see Section \ref{sec:cubic-covers}). 

Assume first that the $U_i$ are all distinct. From the assumption $(X-A)^2 \neq 4B$, we have $U_i^2\ne B$, and the second coordinate is $V_i=\frac{B^2Y}{U_i^2-B}$. Hence the Galois action on the $U_i$ determines the cubic étale fibre.

We claim that the class of $\eta$ in $\bigO_{F, T_F}/\bigO_{F, T_F}^{\times 3}$, considered modulo inversion, determines this Galois action up to isomorphism. Suppose first that $q'$ is associated to another point with the same algebra $F$ and the same cube class of $\eta$. Then $\alpha=q'/q\in U^1_{F,T}$ satisfies $\alpha^2\in(U^1_{F,T})^3$. If $\alpha^2=\mu^3$ with $\mu\in U^1_{F,T}$, then $\lambda=\frac{\alpha}{\mu}$ satisfies $\lambda^3=\alpha$ and $N(\lambda)=1$. 
Suppose that $q'=q\lambda^3$ for some $\lambda\in U_{F,T}^1$, and choose $z'=\lambda z$, so that $(z')^3=Bq'$. Write $U_i=\zeta^i z+\zeta^{-i}B/z$ and $U_i'=\zeta^i z'+\zeta^{-i}B/z'$, for $i\in\mathbb Z/3\mathbb Z$. We show that the correspondence $U_i\mapsto U_i'$ is $G_K$-equivariant. Let $\sigma\in G_K$ and write $\sigma(\zeta)=\zeta^{\chi(\sigma)}$, where $\chi(\sigma)\in\{\pm1\}$. If $\sigma$ fixes $F$, then $\sigma(\lambda)=\lambda$ and $\sigma(z)=\zeta^j z$ for some $j\in\mathbb Z/3\mathbb Z$. Hence $\sigma(z')=\zeta^j z'$, and therefore:
\[
\sigma(U_i)=U_{\chi(\sigma)i+j},
\qquad
\sigma(U_i')=U_{\chi(\sigma)i+j}'
\]
If $\sigma$ acts nontrivially on $F$, then $\sigma(\lambda)=\lambda^{-1}$, since $N_{F/K}(\lambda)=1$. Moreover, $\sigma(z)= \frac{\zeta^j B}{z}$ for some $j\in\mathbb Z/3\mathbb Z$, since $z^3=Bq$ and $N_{F/K}(q)=B$. Thus $\sigma(z')= \frac{\zeta^j B}{z'}$, and consequently:
\[
\sigma(U_i)=U_{-j-\chi(\sigma)i},
\qquad
\sigma(U_i')=U_{-j-\chi(\sigma)i}'
\]
Thus, in both cases, $\sigma$ induces the same permutation of the two triples under the correspondence $U_i\mapsto U_i'$. This gives a $G_K$-equivariant bijection between their sets of roots, and hence an isomorphism of the corresponding cubic étale $K$-algebras. The same argument applies when $F$ is split, by working componentwise. Finally, replacing $q$ by $\frac{B}{q}$ corresponds to replacing $z$ by $B/z$, which sends $U_i$ to $U_{-i}$ and therefore only reverses the labeling of the roots. This proves the claim.

The zero cube class gives a reducible fibre. Indeed, $[\eta]=0$ implies $[Bq]^2=[B^3\eta]=0$ in $F^{\times}/F^{\times3}$, hence there exists $z \in F$ such that $Bq=z^3$. If $F$ is a field, one can choose this cube root with norm $B$. Indeed, since $N_{F/K}(z)^3=B^3$, we have $\frac{N_{F/K}(z)}{B}=\xi$ for some $\xi\in\mu_3(K)$. As $\xi^3=1$, replacing $z$ by $\xi z$ preserves the equality $z^3=Bq$. Moreover, since $[F:K]=2$, we have $N_{F/K}(\xi z)=\xi^2N_{F/K}(z)=\xi^3B=B$. Thus, we may assume that $N_{F/K}(z)=B$. Then, $U=z+ \frac{B}{z}=\operatorname{Tr}_{F/K}(z)$ belongs to $K$ and gives a $K$-point of the fibre. In the split case, the same conclusion follows by choosing one cube root in $K$. Thus only the nonzero classes of $U^1_{F,T}/(U^1_{F,T})^3$, modulo inversion, can yield irreducible fibres. There are exactly $\frac{1}{2}(3^{\epsilon(F,T)}-1)$ such classes.

The points excluded at the start do not yield irreducible fibres either. If $(X-A)^2=4B$, write $\beta= \frac{X-A}{2}$, so $B=\beta^2$. Then, $(U,V)=(2\beta,0) \in C_{A,B}(K)$ and maps to $(X,0)$. Since there is at most two such elliptic points, this accounts for the  additional $2$ in the bound for all fibre classes.

Finally, $2E_{A,B}(K)\subseteq\varphi \left(D(K)\right)$ because $\varphi\widehat\varphi=[2]$. Since $\delta_{\phi}(\phi(D(K))) = 0$, we obtain $|\mathscr F|\leq|E_{A,B}(K)/2E_{A,B}(K)|=2^{r+e}$. Combining this with the unit-rank bounds preceding the proposition gives the last inequality.
\end{proof}

\section{Mordell-Weil rank of the Jacobians of the twisted curves}
\label{boundMWRank}

We retain the notation of the preceding sections. The arguments below apply to any degree $3$ cover $\pi:C\longrightarrow E$ of an elliptic curve by a genus $2$ curve, totally ramified above one point, and whose Galois closure $f:Z\longrightarrow E$ has constant Galois group $G=S_3$ over $K$. In the case of the Legendre family, we have $C=C_t$, $Z=C_t^{\Gal}$ and $E=E_t$. Let $H\subset G$ have order $2$, identify $C=Z/H$, and write $\rho:Z\longrightarrow C$ for the quotient. Set $P=\ker(\pi_*:\Jac(C)\longrightarrow E)^0$, where the superscript $0$ denotes the identity component. Thus $P$ is an elliptic curve over $K$. For an elliptic curve $A/K$ and a finite étale $K$-algebra $L=\prod_jL_j$, we put $r_A(L)=\sum_j\rk_{\Z}A(L_j)$.

\begin{lemma}
\label{lem:conducteurJac}
Suppose that $Z$ has a smooth proper model $\mathcal{Z}$ over $\bigO_{K,S}$ and that the action of $G$ extends to this model. Let $\chi\in H^1(\bigO_{K,S},G)$. Then, $^{\chi}Z$ and its Jacobian have good reduction outside $S$. The elliptic curve $P$ also has good reduction outside $S$ if $C$ has good reduction outside $S$.
\end{lemma}

\begin{proof}
Since the torsor defining $\chi$ is finite étale over $\bigO_{K,S}$, twisting the smooth proper model $\mathcal{Z}$ of $Z$ by this torsor produces a model $~^{\chi}\mathcal{Z}$ which becomes isomorphic to $\mathcal{Z}$ after finite étale base change. Properness and smoothness descend for this base change. Its relative Jacobian is an abelian scheme, which proves the first assertion. For the last assertion, choose a prime $\ell$ different from the residue characteristic at a place outside $S$. The inclusion $P\longrightarrow\Jac(C)$ embeds $V_\ell(P)$ into the unramified representation $V_\ell(\Jac(C))$. The Néron-Ogg-Shafarevich criterion gives good reduction of $P$.
\end{proof}

\begin{proposition}
\label{prop:equivariantPrym}
There are $K$-isogenies:
\[
\Jac(C)\sim_K E\times P,\qquad
\Jac(Z)\sim_K E\times\ker\bigl(P^3\xrightarrow{\,+\,}P\bigr) \sim_K E \times P^2
\]
The isogeny $\Jac(Z)\sim_K E\times\ker\bigl(P^3\xrightarrow{\,+\,}P\bigr)$ may be chosen $S_3$-equivariantly, with trivial action on $E$ and the permutation action on $P^3$.
\end{proposition}

\begin{proof}
Since $\pi_*\pi^*=[3]$, the intersection of $\pi^*E$ and $P$ is finite. Since $\dim(\pi^*E)+\dim(P)=2$, addition gives the first isogeny. Let $j:P\hooklongrightarrow\Jac(C)$ be the inclusion, and set $a=\rho^*j$. The kernel of $\rho^*$ is finite, because $\rho_*\rho^*=[2]$, so $a(P)$ is an elliptic subvariety of $\Jac(Z)$. Moreover, $H$ fixes $a$ pointwise. For representatives $g_1,g_2,g_3$ of $G/H$, set $a_i=g_i\circ a$, where, by a slight abuse of notation, we use $g_i$ to denote both the $K$-automorphism $g_i:Z \overset{\sim}{\longrightarrow} Z$ and the induced $K$-automorphism $(g_i)_*:\Jac(Z) \overset{\sim}{\longrightarrow} \Jac(Z)$. These homomorphisms are well defined independently of the representatives, and are permuted by $G$.

Let $A=\ker(f_*:\Jac(Z)\longrightarrow E)^0$. Each $a_i$ has image in $A$, since $f_*a_i=f_*a=\pi_*\rho_*\rho^*j=2\pi_*j=0$. Moreover, the homomorphism $a_1+a_2+a_3$ is $G$-invariant. Its image therefore lies in $(\Jac(Z)^G)^0$, which we verify to be the image of $f^*:E\longrightarrow\Jac(Z)$. Since $f_*f^*=[6]$, the intersection of this image with $A$ is finite. Then, the image of a homomorphism from the connected variety $P$ to this finite group is trivial, so $a_1+a_2+a_3=0$.

Consider $\Phi:P^3\longrightarrow A$, defined by $\Phi(p_1,p_2,p_3)=\sum_{i=1}^{3} a_i(p_i)$. We claim that its image has dimension $2$. To prove this, suppose that it has dimension $1$. Then, all three elliptic subvarieties $a_i(P)$ coincide with an elliptic curve $B\subset A$. The subgroup $g_iHg_i^{-1}$ fixes $a_i(P)=B$ pointwise. These three subgroups generate $S_3$, so $B$ is fixed pointwise by $G$. This contradicts the finiteness of $A\cap(\Jac(Z)^G)^0$. Thus $\Phi$ is surjective and its kernel has dimension $1$. Since its kernel contains the diagonal copy of $P$, it induces an isogeny $P^3/\operatorname{diag}(P)\longrightarrow A$. Moreover, the natural homomorphism from $\ker(P^3\xrightarrow{+}P)$ to this quotient is an isogeny with kernel  the diagonal $P[3]$. All these homomorphisms are $G$-equivariant. Finally, addition $f^*E\times A\longrightarrow\Jac(Z)$ is an isogeny because $f_*f^*=[6]$ and $\dim A=2$.
\end{proof}

For $\chi\in H^1(K,S_3)$, let $L_\chi$ be the cubic étale $K$-algebra corresponding to the action of $\operatorname{Gal}(\Kbar/K)$ on the three cosets $G/H$. We recall that, given $\chi : \Gal(\Kbar/K) \longrightarrow S_3$ a representative of its class, we consider on $\Kbar^3$ the twisted Galois action given by $(\gamma \star a)_i = \gamma(a_{\chi(\gamma)(i)}) $ for $i \in \{1, 2, 3\}$. The cubic étale $K$-algebra $L_\chi$ is, by definition, $L_\chi = \{ (a_1, a_2, a_3) \in \Kbar^3 : a_{\chi(\gamma)(i)} = \gamma(a_i) \}$.
Write $N_{L_\chi/K}:\operatorname{Res}_{L_\chi/K}(P_{L_\chi})\longrightarrow P$ for the sum of the three conjugate points.

\begin{proposition}
\label{prop:rkbound3torsion}
\label{prop:tracezeroRank}
For every $\chi\in H^1(K,S_3)$, there is a $K$-isogeny:
\[
\Jac(^{\chi}Z)\sim_K E\times\ker\bigl(N_{L_\chi/K}:\operatorname{Res}_{L_\chi/K}(P_{L_\chi})\longrightarrow P\bigr)
\]
In particular, the following exact rank formula holds:
\[
\rk_{\Z}\Jac(^{\chi}Z)(K)=r_E(K)+r_P(L_\chi)-r_P(K)
\]
If $L_\chi$ is a field, $r_P(L_\chi) = \rk_{\Z}(L_\chi)$. If $L_\chi=K\times F$ with $F=K(\sqrt d)$ quadratic, the formula becomes $r_E(K)+r_P(K)+r_{P^{(d)}}(K)$, and if $L_\chi=K^3$, it becomes $r_E(K)+2r_P(K)$.
\end{proposition}

\begin{proof}
We twist the equivariant isogeny in Proposition \ref{prop:equivariantPrym} by $\chi$. The $E$ factor is unchanged because $G$ acts trivially on it. The permutation twist is $\operatorname{Res}_{L_\chi/K}(P_{L_\chi})$, and its sum homomorphism descends to $N_{L_\chi/K}$. The kernel is connected, since after base change to $\Kbar$ it is the kernel of $P^3\xrightarrow{+}P$, which is isomorphic to $P^2$. This proves the isogeny assertion.

The composition of the diagonal homomorphism $P\longrightarrow\operatorname{Res}_{L_\chi/K}(P_{L_\chi})$
with the norm map equals $[3]$. The norm is therefore surjective on Mordell-Weil groups after tensoring with $\Q$. Taking ranks in its kernel gives $r_P(L_\chi)-r_P(K)$, as asserted. For a quadratic field $F/K$, it is well-known that $r_P(F)=r_P(K)+r_{P^{(d)}}(K)$. The final statements follow by substitution.
\end{proof}

\begin{proposition}
\label{prop:rkbound3torsionCti}
Suppose that an order $2$ subgroup $^{\chi}H_i$ of the twisted group $^{\chi}G$ is defined over $K$. Then the quotient cover $^{\chi}Z/{}^{\chi}H_i\longrightarrow E$ is $K$-isomorphic to $C\longrightarrow E$. In particular:
\[
\rk_{\Z}\Jac(^{\chi}Z/{}^{\chi}H_i)(K)=r_E(K)+r_P(K)
\]
\end{proposition}

\begin{proof}
Choose a representative of $\chi$ and identify the geometric subgroup of order $2$ of ${}^{\chi}G$ defined over $K$ with $H_i\subseteq S_3$. Since $H_i$ is defined over $K$, we have that $\chi(\gamma)H_i\chi(\gamma)^{-1}=H_i$ for every $\gamma\in\operatorname{Gal}(\Kbar/K)$. The normalizer of a transposition subgroup in $S_3$ is the subgroup itself. Hence $\chi(\gamma)\in H_i$ for every $\gamma$. Since $H_i$ acts trivially on $Z/H_i$, its induced twisting datum on this quotient is trivial. Thus $^{\chi}Z/{}^{\chi}H_i\simeq_K Z/H_i$. The three order $2$ subgroups are conjugate by elements of the constant group $G$, so the three untwisted quotient covers are $K$-isomorphic over $E$. The rank formula now follows from Proposition \ref{prop:equivariantPrym}.
\end{proof}

For a finite étale $K$-algebra $F=\prod_j F_j$, let $S_{F_j}$ denote the set of places of $F_j$ lying above $S$, set $S_F=\coprod_j S_{F_j}$ and put:
\[
\bigO_{F,S_F}=\prod_j\bigO_{F_j,S_{F_j}},
\qquad
\Cl(\bigO_{F,S_F})
=\prod_j\Cl(\bigO_{F_j,S_{F_j}})
\]
We set $c_2(F,S)=\dim_{\F_2}\Cl(\bigO_{F,S_F})[2]$, and:
\begin{align*}
&F(S,2)=\{[a]\in F^\times/F^{\times2}:v(a)\equiv0\pmod2\text{ for every }v\notin S_F\},\\
&\kappa_S(F)=|S_F|+c_2(F,S)
\end{align*}
Using the exact sequence:
$$1 \longrightarrow \frac{\bigO_{F, S}^\times}{\bigO_{F, S}^{\times 2}} \longrightarrow F(S, 2) \longrightarrow \Cl(\bigO_{F, S})[2] \longrightarrow 1$$
together with Dirichlet's theorem, one has $\dim_{\F_2}F(S,2)=\kappa_S(F)$.

\begin{lemma}
\label{lem:etale2descent}
Let $A/K$ be an elliptic curve, and let $F_A$ be the cubic étale algebra of its nonzero points of order $2$. Suppose that $S$ contains the archimedean places, the places above $2$, and every place of bad reduction of $A$. For every finite étale $K$-algebra $L$, put $F_{A,L}=F_A\otimes_K L$. Then:
\[
r_A(L)+\dim_{\F_2}A(L)[2]\leq\dim_{\F_2}\operatorname{Sel}_2(A/L)\leq\kappa_S(F_{A,L})-\kappa_S(L)
\]
Here, when $L$ is a product of fields, the $2$-Selmer group is understood as the product of the corresponding $2$-Selmer groups.
\end{lemma}

\begin{proof}
It suffices to prove the result when $L$ is a field, because all the groups and dimensions in the assertion are additive over the factors of $L$. Over a separable closure of $L$, the three nonzero elements of $A[2]$ are permuted by Galois. The Weil pairing $e(\cdot, \cdot)$ identifies $A[2]$ with the kernel of the product homomorphism $\mu_2^3\longrightarrow\mu_2$ through $P \in A[2] \longmapsto \big(e(P, P_1), e(P, P_2), e(P, P_3) \big)$ where $\{P_1, P_2, P_3 \} = A[2] \setminus \{ O_A \}$, compatibly with this permutation action. We therefore have an exact sequence of finite étale group schemes over $L$:
\[
1\longrightarrow A[2]\longrightarrow\operatorname{Res}_{F_{A,L}/L}\mu_2\xrightarrow{N}\mu_2\longrightarrow 1
\]
The norm map on rational points is surjective, since the diagonal element $(-1,-1,-1)$ has norm $-1$. The long exact cohomology sequence, together with Shapiro's lemma and Kummer theory, therefore yields a canonical identification:
\[
H^1(L,A[2])=\ker\bigl(F_{A,L}^\times/F_{A,L}^{\times2}\xrightarrow{N}L^\times/L^{\times2}\bigr)
\]
and the Kummer homomorphism injects $A(L)/2A(L)$ into this group.

At a finite place $v\notin S_L$, the elliptic curve $A$ has good reduction and $2$ is invertible in $\bigO_{L_v}$. Let $\mathcal A_v/\bigO_{L_v}$ denote its Néron model, which is an abelian scheme. The multiplication-by-$2$ map extends to a finite étale morphism $[2]:\mathcal A_v\longrightarrow\mathcal A_v$. By properness, every point $P\in A(L_v)$ extends uniquely to a section of $\mathcal A_v$ over $\bigO_{L_v}$. Its inverse image under $[2]$ is a finite étale
$\mathcal A_v[2]$-torsor, so its Kummer class is unramified. The same holds for the corresponding squareclasses in the étale algebra $F_{A,L}\otimes_L L_v$. 
Consequently, both the global Kummer image and the
$2$-Selmer group are contained in $\ker\left(F_{A,L}(S,2)\xrightarrow{N}L(S,2) \right)$. The $2$-Selmer group is precisely the subgroup of this
kernel consisting of classes satisfying the local Kummer
conditions at every place of $L$.

Moreover, this norm map on squareclasses is surjective. Indeed, the diagonal inclusion sends $a$ to a class with norm $a^3$, which equals $a$ modulo squares, and the diagonal inclusion maps $L(S,2)$ into $F_{A, L}(S,2)$. The dimension of its kernel is therefore exactly $\kappa_S(F_{A,L})-\kappa_S(L)$. Finally, the structure theorem for the finitely generated group $A(L)$ gives $\dim_{\F_2}A(L)/2A(L)=r_A(L)+\dim_{\F_2}A(L)[2]$. Imposing the remaining local Kummer conditions gives the $2$-Selmer group and can only decrease the upper bound.
\end{proof}

\begin{corollary}
\label{cor:rankClassGroupExact}
Assume that $S$ contains the places above $2$ and the places of bad reduction of $P$. Let $F_P$ be the cubic étale algebra of $P[2]\setminus\{0\}$. For $\chi\in H^1(K,S_3)$, set $M_\chi=F_P\otimes_K L_\chi$ and $d_\chi=\dim_{\F_2}P(L_\chi)[2]$. Then:
\[
\begin{split}
\rk_{\Z}\Jac(^{\chi}Z)(K)
&\leq r_E(K)-r_P(K)+\kappa_S(M_\chi)-\kappa_S(L_\chi)-d_\chi\\
&\leq r_E(K)-r_P(K)+6|S|+c_2(M_\chi,S)-c_2(L_\chi,S)-d_\chi
\end{split}
\]
\end{corollary}

\begin{proof}
Combine Proposition \ref{prop:tracezeroRank} with Lemma \ref{lem:etale2descent}, applied to $A=P$ and $L=L_\chi$. Each place of $L_\chi$ has at most three places above it in $M_\chi$, so $|S_{M_\chi}|-|S_{L_\chi}|\leq2|S_{L_\chi}|\leq6|S|$. This proves the second inequality.
\end{proof}

\subsection{Bound for the rank in terms of the conductor}
\label{sec:cornell-fibres}

Throughout this subsection:
\begin{itemize}
\item $K$ is a number field, $d=[K:\mathbb Q]$, $G_K=\operatorname{Gal}(\overline K/K)$, and $D_K=|\Delta_{K/\mathbb Q}|$. 
\item If $T$ is a finite set of places which contain the archimedean places, put $T_f=T\setminus M_K^\infty$. If $H/K$ is a finite extension, $T_H$ is the set of places of $H$ above $T$ and $(T_H)_f$ is its subset of finite places.
\item For a number field $H$, write $r_3(H)=\dim_{\mathbb F_3}\operatorname{Cl}(\mathcal O_H)[3]$ and $D_H=|\Delta_{H/\mathbb Q}|$.

\item For an elliptic curve $A/K$ and a finite étale $K$-algebra $L=\prod_i L_i$, recall that we put:
\[
 r_A(L)=\sum_i\operatorname{rk}_{\mathbb Z}A(L_i)
\]
\item Let $A,B\in K$ with $B(A^2-4B)\ne0$, recall that:
\[
 E_{A,B}:\quad Y^2=X\bigl((X-A)^2-4B\bigr)
\]
To simplify notation, we write $E=E_{A, B}$ whenever the parameters $A$ and $B$ are clear from the context.
We write $0_E$ for its origin, $T_E=(0,0)$, and $N_{E/K}$ for its conductor ideal. Set:
\[
 \begin{gathered}
 N_{E/K}=N_{K/\mathbb Q}(N_{E/K}),\qquad
 T_0(E)=M_K^\infty\cup\{v:v\mid6N_{E/K}\},\\
 R_{E/K}=\prod_{\substack{v\mid N_{E/K}\\v\nmid6}}Nv
 \end{gathered}
\]
Thus $R_{E/K}\le N_{E/K}$.
\item Let $D:w^2=q(q^2+Aq+B)$, with $T_D=(0,0)$, and let $\varphi:D\to E$ be the degree $2$ isogeny (see Section \ref{sec:cubic-covers}). Its connecting homomorphism is:
\[
 \delta_\varphi:E(K)\longrightarrow H^1(K,\mathbb Z/2\mathbb Z)
 \simeq K^\times/K^{\times2}
\]

\item Recall that we set $P=\ker\bigl(\pi_*:\operatorname{Jac}(C)\to E\bigr)^0$.
Choose $S$ as in Proposition \ref{prop:general-arithmetic-models}, and let $T\supseteq S$. Thus $A,B\in\mathcal O_{K,T}$, $6B(A^2-4B)\in\mathcal O_{K,T}^{\times}$, and $T_0(E)\subseteq S\subseteq T$. Write $\Pi$ for the resulting $S_3$-torsor over $\mathcal E\setminus\mathcal O_E$, and let $\theta_{\Pi,T}$ be its set of fibre classes as in Proposition \ref{ChevalleyWeilTheorem}.
\item For $[\chi]\in\theta_{\Pi,T}$, choose a continuous representative $\chi:G_K\to S_3$. Let $L_\chi$ be the corresponding cubic étale $K$-algebra, let ${}^{\chi}Z$ be the twist of $Z$ by $\chi$, and set ${}^{\chi}J=\operatorname{Jac}({}^{\chi}Z)$. Put
\[
 \begin{gathered}
 K_\chi=\overline K^{\ker\chi},\qquad
 D_\chi=\overline K^{\ker(\operatorname{sgn}\circ\chi)},\\
 K_3=K(E[3]),\qquad F_\chi=K_3D_\chi,\qquad N_\chi=K_3K_\chi
 \end{gathered}
\]
The field $K_\chi$ is the splitting field of $L_\chi$. 
\item Let $t_\chi$ be the number of finite places of $F_\chi$ that ramify in $N_\chi/F_\chi$, and define:
\[
 g_\chi:=r_P(L_\chi)-r_P(K)
\]
\end{itemize}

For $R\in E(K)\setminus\{0_E\}$, let $\chi_R:G_K\to S_3$ represent the fibre of $f$ at $R$, understood as a finite étale torsor.

\begin{lemma}\label{lem:character}
For every $R\in E(K)$:
\[
 \delta_\varphi(R)=
 \begin{cases}
 [1] & \text{if } R=0_E\\
 [A^2-4B] & \text{if } R=T_E\\
 [X(R)] & \text{if } R\ne0_E,T_E
 \end{cases}
\]
The class $\delta_\varphi(R)$ is unramified at every finite place of good reduction of $E$ not dividing $2$. Moreover, for every $R\ne0_E$:
\[
 [\operatorname{sgn}\circ\chi_R]=[-3]\,\delta_\varphi(R)
 \quad\text{in }K^\times/K^{\times2}
\]
Consequently $\operatorname{sgn}\circ\chi_R$ is unramified outside $T_0(E)$.
\end{lemma}

\begin{proof}

The formula for the isogeny in Section \ref{sec:cubic-covers} gives:
\[
\varphi^*X=q+A+\frac{B}{q}=\left(\frac{w}{q}\right)^2
\]
Thus, writing $h=w/q$, we have $h^2=\varphi^*X$. Since $\varphi:D\to E$ has degree $2$, the induced extension of function fields is quadratic, and therefore $K(D)=K(E)(\sqrt{X})$. In particular, $\varphi$ is the quadratic cover of $E$ defined by adjoining a square root of $X$. Its nontrivial automorphism acts by $\sqrt{X}\mapsto-\sqrt{X}$ and corresponds to translation by the nontrivial point of $\ker\varphi$.

The exact sequence of $G_K$-modules:
\[
0\longrightarrow\ker\varphi\longrightarrow D(\overline K)\xrightarrow{\varphi}E(\overline K)\longrightarrow0
\]
induces a connecting homomorphism $\delta_\varphi:E(K)\to H^1(K,\ker\varphi)$. Since $\ker\varphi$ has order $2$, it is canonically identified with $\mu_2$, and the Kummer isomorphism gives $H^1(K,\ker\varphi)\simeq K^\times/K^{\times2}$.

Let $R\in E(K)$, with $R\neq O_E,T_E$, and choose $Q\in D(\overline K)$ such that $\varphi(Q)=R$. By definition, $\delta_\varphi(R)$ is represented by the cocycle $\sigma\mapsto\sigma(Q)-Q$. Since $h(Q)^2=X(R)$ and the nontrivial element of $\ker\varphi$ sends $h(Q)$ to $-h(Q)$, this cocycle corresponds, under the identification $\ker\varphi\simeq\mu_2$, to:
\[
\sigma\longmapsto\frac{\sigma(h(Q))}{h(Q)}
=\frac{\sigma(\sqrt{X(R)})}{\sqrt{X(R)}}
\]
Hence $\delta_\varphi(R)=[X(R)]$.

At $O_E$, the fibre contains the $K$-rational point $O_D$, since $\varphi(O_D)=O_E$. Thus $\delta_\varphi(O_E)=[1]$.

At $T_E=(0,0)$, the function $X$ vanishes, so the preceding expression cannot be evaluated directly. However, the equation $Y^2=X((X-A)^2-4B)$ gives $\frac{X}{Y^2}=\frac{1}{(X-A)^2-4B}$. Since $A^2-4B\neq0$, this function is a unit in the local ring $\mathcal O_{E,T_E}$. Moreover, $K(E)\left(\sqrt{X}\right) = K(E)\left(\frac{\sqrt{X}}{Y} \right)$, so the quadratic cover is locally described by $U^2=\frac{X}{Y^2}=\frac{1}{(X-A)^2-4B}$, with $U=\frac{\sqrt{X}}{Y}$.
Specializing at $T_E$ gives $U^2=1/(A^2-4B)$. Therefore, the fibre above $T_E$ represents the squareclass $[(A^2-4B)^{-1}]=[A^2-4B]$.

Consequently:
\[
\delta_\varphi(R)=
\begin{cases}
[1] & \text{if }R=O_E,\\
[A^2-4B] & \text{if }R=T_E,\\
[X(R)] & \text{if }R\neq O_E,T_E
\end{cases}
\]

By Lemma \ref{lem:general-Galois-S3}, $K(Z)=K(C)(\sqrt{-3X})$. The subgroup $A_3\subset S_3$ fixes $\sqrt{-3X}$, and both $K(Z)^{A_3}$ and $K(E)(\sqrt{-3X})$ have degree $2$ over $K(E)$. Hence $K(Z)^{A_3}=K(E)(\sqrt{-3X})$.
The quotient $Z/A_3\to E$ is therefore the quadratic twist of $\varphi:D\to E$ by $-3$. 
Both $\varphi:D\to E$ and $Z/A_3\to E$ are finite étale double covers. Since every finite étale double cover is naturally a $\mathbb Z/2\mathbb Z$-torsor, both define classes in $H^1_{\mathrm{\acute et}}(E,\mathbb Z/2\mathbb Z)$ and the second cover is the quadratic twist of the first by $[-3]\in H^1(K,\mu_2)$. By the usual description of twisting as the contracted product of torsors, their cohomology classes satisfy $[Z/A_3]=[D]+p^*[-3]$ where $p:E\to\operatorname{Spec}K$ is the structural morphism. Pulling back along any $R\in E(K)$ gives $[(Z/A_3)_R]=[-3]\delta_\varphi(R)$.
On the other hand, for $R\neq O_E$, the fibre $Z_R$ is an $S_3$-torsor represented by $\chi_R$. Since $\ker(\operatorname{sgn})=A_3$, the quotient of the $S_3$-torsor $Z_R$ by $A_3$ is a $\mathbb Z/2\mathbb Z$-torsor whose class is represented by $\operatorname{sgn}\circ\chi_R$.
Since taking quotients of finite étale torsors commutes with base change, one has $Z_R/A_3 =(Z\times_E\operatorname{Spec}K)/A_3 \simeq (Z/A_3)\times_E\operatorname{Spec}K =(Z/A_3)_R$.
Consequently:
\[
[\operatorname{sgn}\circ\chi_R]=[(Z/A_3)_R]=[-3]\delta_\varphi(R)
\]

Let $v\nmid2$ be a finite place of good reduction of $E$. Since $D$ is $K$-isogenous to $E$, it also has good reduction at $v$. The isogeny extends to an isogeny between their Néron models over $\mathcal O_v$, which are abelian schemes, and its kernel is finite étale of order $2$. By properness, every $R\in E(K_v)$ extends uniquely to a
section of the Néron model of $E$ over $\mathcal O_v$. Pulling back the extended isogeny along this section gives a finite étale torsor over $\mathcal O_v$. Therefore, $ \delta_\varphi(R)\in \operatorname{Im}\!\left(H^1_{\mathrm{\acute et}}(\mathcal O_v,\mathbb Z/2\mathbb Z) \longrightarrow H^1(K_v,\mathbb Z/2\mathbb Z)\right)$, so $\delta_\varphi(R)$ is unramified at $v$. At $v\nmid6$, the class $[-3]$ is also unramified. The final assertion follows.
\end{proof}

\begin{proposition}\label{prop:tower}
For every $[\chi]\in\theta_{\Pi,T}$, the extension $F_\chi/K$ is Galois and unramified outside $T_0(E)$, and one has:
\[
 [K_3:K]\le48,\qquad [F_\chi:K]\le96,\qquad [N_\chi:K]\leq 288
\]
Moreover, the extension $N_\chi/F_\chi$ is trivial or cyclic of degree $3$, and the following inequalities hold:
\begin{align}
 t_\chi&\le |(T_{F_\chi})_f|\le96|T_f|\label{eq:cornell-ramification}\\
 r_3(N_\chi)&\le3\bigl(t_\chi+r_3(F_\chi)\bigr)\label{eq:cornell-bound}\\
 D_{F_\chi}&\le c_dD_K^{96}R_{E/K}^{95}\label{eq:Fdisc}\\
 r_3(F_\chi)&\le96\log_3D_K+95\log_3R_{E/K}+C_d \label{eq:cornell-baseclass}
\end{align}
where the constants $c_d$ and $C_d$ depend only on $d$.
\end{proposition}

\begin{proof}
The mod $3$ representation gives an injection $ \operatorname{Gal}(K_3/K)\hookrightarrow\operatorname{GL}_2(\mathbb F_3)$, and $|\operatorname{GL}_2(\mathbb F_3)|=48$. Moreover, $\operatorname{Gal}(K_\chi/K)=\operatorname{Im}\chi\subseteq S_3$ and $\operatorname{Gal}(K_\chi/D_\chi)=\operatorname{Im}\chi\cap A_3$.
Consequently $N_\chi/F_\chi$ is trivial or cyclic of degree $3$, and the three degree bounds follow from the definitions.

The Néron-Ogg-Shafarevich criterion shows that $K_3/K$ is unramified outside the places above $3$ and the bad reduction places of $E$. By Lemma~\ref{lem:character}, $D_\chi/K$ is unramified outside $T_0(E)$. Hence so is their compositum $F_\chi/K$.

By Proposition \ref{prop:general-arithmetic-models}, $\Pi$ is an $S_3$-torsor over $\mathcal E\setminus\mathcal O_E$ over $\mathcal O_{K,T}$. Since $[\chi]\in\theta_{\Pi,T}$, $[\chi]\in\theta_{\Pi,T}$ is unramified outside $T$, and thus $K_\chi/K$ is unramified outside $T$. Since unramified extensions remain unramified after base change, $N_\chi/F_\chi$ can ramify only at places above $T$. This proves \eqref{eq:cornell-ramification}.

The algebra $M_\chi=F_P\otimes_KL_\chi$ of Corollary \ref{cor:rankClassGroupExact} is also unramified outside $T$, in the sense that each of its field factors is. Indeed, $L_\chi$ is unramified there by the preceding argument. Moreover, by Lemma \ref{lem:conducteurJac}, $P$ has good reduction outside $T$. Since the places above $2$ belong to $T$, the $2$-torsion of $P$ is finite étale outside $T$, and so is the algebra $F_P$ of its nonzero $2$-torsion points.

If $N_\chi/F_\chi$ is cyclic of degree $3$, Theorem 2 of \cite{genusTheory} yields:
\[
 r_3(N_\chi)\le
 \begin{cases}
 3\bigl(t_\chi-1+r_3(F_\chi)\bigr) & \text{if } t_\chi\ge1\\
 3r_3(F_\chi) & \text{if } t_\chi=0
 \end{cases}
\]
If $N_\chi=F_\chi$, then $r_3(N_\chi)=r_3(F_\chi)$. In all cases \eqref{eq:cornell-bound} follows.

Put $n=[F_\chi:K]$. The Galois group of $F_\chi/K$ embeds in $\operatorname{GL}_2(\mathbb F_3)\times\{\pm1\}$, so $n\mid96$. In particular, ramification outside residue characteristics $2$ and $3$ is tame. The exponent in the relative discriminant at such a ramified place is at most $n-1$, and these places are among the bad reduction places of $E$. At places above $2$ and $3$, Proposition 1 of the different bound of Ooe-Top \cite{OT}, applied with $n\le96$, bounds their total contribution to the discriminant norm by a constant depending only on $d$. Thus
\[
 D_{F_\chi}
 =D_K^nN_{K/\mathbb Q}(\mathfrak d_{F_\chi/K}) \le c_dD_K^nR_{E/K}^{n-1} \le c_dD_K^{96}R_{E/K}^{95}
\]
By the Landau-Siegel bound (see Lemma \ref{lem:Landau-Siegel}), since $[F_\chi:\mathbb Q]\le96d$, one obtains:
\[
 |\operatorname{Cl}(\mathcal O_{F_\chi})| \le c_d D_{F_\chi}^{1/2} (1+\log D_{F_\chi})^{96d-1} \le c_d'D_{F_\chi}
\]
As $3^{r_3(F_\chi)}\le|\operatorname{Cl}(\mathcal O_{F_\chi})|$, the last two inequalities imply \eqref{eq:cornell-baseclass}.
\end{proof}

\begin{lemma}[Theorem 2, \cite{OT}]
\label{lem:kummer}
Let $H$ be a number field, $A/H$ an elliptic curve with $A[3]\subseteq A(H)$ and $U$ a finite set of places containing the archimedean places, the places above $3$, and the bad reduction places of $A$. Then:
\[
 \operatorname{rk}_{\mathbb Z}A(H)\le2\bigl(|U|+r_3(H)-1\bigr)
\]
\end{lemma}
\begin{proof}
We apply Theorem 2 of \cite{OT}, with $m=3$ and $\dim A=1$. It gives:
\[
 \dim_{\mathbb F_3}A(H)/3A(H) \leq 2\bigl(|U|+r_3(H)\bigr)
\]
Since $A[3]\subseteq A(H)$, one has $\dim_{\mathbb F_3}A(H)/3A(H) =\operatorname{rk}_{\mathbb Z}A(H)+2$. The claimed inequality follows.
\end{proof}

\begin{lemma}\label{lem:geometry}
The elliptic curves $E$ and $P$ have good reduction outside $T$, and there is an isomorphism of $G_K$-modules $E[3]\simeq P[3]$.

Moreover, both ${}^{\chi}Z$ and ${}^{\chi}J$ have good reduction outside $T$, and one has:
\[
 {}^{\chi}J\sim_K E\times\mathcal A_\chi,
 \qquad
 \mathcal A_\chi=
 \ker\!\left(N_{L_\chi/K}:\operatorname{Res}_{L_\chi/K}(P_{L_\chi})\to P\right)
\]
with $\dim_{\Q}\left(\mathcal A_\chi(K)\otimes\mathbb Q \right) = g_\chi=r_P(L_\chi)-r_P(K)\ge0$. Furthermore, there is a $N_\chi$-isomorphism $(\mathcal A_\chi)_{N_\chi}\simeq P_{N_\chi}^{\,2}$.
\end{lemma}

\begin{proof}
Since Proposition \ref{prop:general-arithmetic-models} gives smooth projective models of $E$, $C$, and $Z$ outside $T$, and extends the $S_3$-action, Lemma \ref{lem:conducteurJac} then gives good reduction of $P$, ${}^{\chi}Z$, and ${}^{\chi}J$ outside $T$.

Since $\pi : C \longrightarrow E$ is of degree $3$ and $g(C)=2$, the morphism $\pi$ is optimal over $\Kbar$, i.e it does not factor through a nontrivial isogeny of elliptic curves. Applying The Frey-Kani's results \cite{FreyKani} to $P=\ker(\pi_*)^0$ therefore gives a $G_K$-equivariant anti-isometry $E[3]\simeq P[3]$.

The isogeny and the rank formula are given by Proposition \ref{prop:rkbound3torsion}. Explicitly, the diagonal map $P\to\operatorname{Res}_{L_\chi/K}(P_{L_\chi})$, followed by $N_{L_\chi/K}$, is multiplication by $3$. Thus the norm is surjective after tensoring the groups of $K$-points with $\mathbb Q$, and
\[
 \operatorname{rk}_{\mathbb Z}\mathcal A_\chi(K) =r_P(L_\chi)-r_P(K)=g_\chi\ge0
\]
The field $N_\chi$ contains $K_\chi$, so $L_\chi\otimes_KN_\chi\simeq N_\chi^3$. Over $N_\chi$ the norm is the sum map, and:
\[
 (\mathcal A_\chi)_{N_\chi}
 \simeq\ker\bigl(P_{N_\chi}^3\xrightarrow{\,+\,}P_{N_\chi}\bigr)
 \simeq P_{N_\chi}^{\,2},
 \quad (Q_1,Q_2)\longmapsto(Q_1,Q_2,-Q_1-Q_2)
\]
\end{proof}

\begin{proposition}\label{prop:rank}
For $[\chi]\in\theta_{\Pi,T}$, set $q_\chi=|T_{N_\chi}|+3t_\chi+3r_3(F_\chi)-1$. Then:
\begin{align}
& r_E(N_\chi),\ r_P(N_\chi)\le2q_\chi \label{eq:cornell-elliptic-ranks}\\
&0\le g_\chi\le4q_\chi \label{eq:cornell-gain}\\
&\operatorname{rk}_{\mathbb Z}{}^{\chi}J(K)
 =r_E(K)+g_\chi\le r_E(K)+4q_\chi\le6q_\chi \label{eq:cornell-exact-rank}
\end{align}
In particular, there is a constant $C_d>0$, depending only on $d$, such that:
\begin{align}
 r_3(N_\chi)&\le C_d\bigl(1+|T|+\log D_K+\log N_{E/K}\bigr) \label{eq:classrank}\\
 g_\chi,\ \operatorname{rk}_{\mathbb Z}{}^{\chi}J(K)
 &\le C_d\bigl(1+|T|+\log D_K+\log N_{E/K}\bigr) \label{eq:jacrank}
\end{align}
If an order $2$ subgroup ${}^{\chi}H_i$ of the twisted group ${}^{\chi}S_3$ is defined over $K$, the genus $2$ quotient $C_{\chi,i}={}^{\chi}Z/{}^{\chi}H_i$ satisfies:
\[
 C_{\chi,i}\simeq_K C,
 \qquad
 \operatorname{rk}_{\mathbb Z}\operatorname{Jac}(C_{\chi,i})(K)
 =r_E(K)+r_P(K)\le4q_\chi
\]
\end{proposition}

\begin{proof}
By Lemma \ref{lem:geometry}, $E$ and $P$ have good reduction outside $T$ and, since $K(E[3])\subseteq N_\chi$, one has $E[3]\subseteq E(N_\chi)$ and $P[3]\subseteq P(N_\chi)$. Applying Lemma \ref{lem:kummer} over $N_\chi$ with $U=T_{N_\chi}$ and using \eqref{eq:cornell-bound} gives:
\[
 r_E(N_\chi),\ r_P(N_\chi)
 \le2\bigl(|T_{N_\chi}|+r_3(N_\chi)-1\bigr) \le 2q_\chi
\]
By the isogeny and the split description in Lemma \ref{lem:geometry},
\[
 \begin{gathered}
 \operatorname{rk}_{\mathbb Z}{}^{\chi}J(K)=r_E(K)+g_\chi\\
 g_\chi=\operatorname{rk}_{\mathbb Z}\mathcal A_\chi(K)
 \le\operatorname{rk}_{\mathbb Z}\mathcal A_\chi(N_\chi)
 =2r_P(N_\chi)\le4q_\chi
 \end{gathered}
\]
Also $r_E(K)\le r_E(N_\chi)\le2q_\chi$, proving \eqref{eq:cornell-exact-rank}.

The degree bounds give:
\[
 |T_{N_\chi}|\le288|T|,\qquad
 t_\chi\le96|T_f|,\qquad R_{E/K}\le N_{E/K}
\]
Together with \eqref{eq:cornell-bound} and \eqref{eq:cornell-baseclass}, these inequalities imply \eqref{eq:classrank} and \eqref{eq:jacrank}.

Finally, Proposition \ref{prop:rkbound3torsionCti} identifies $C_{\chi,i}$ with $C$ over $K$ and gives:
\[
 \operatorname{rk}_{\mathbb Z}\operatorname{Jac}(C_{\chi,i})(K)
 =r_E(K)+r_P(K)
\]
Thus, $\operatorname{rk}_{\mathbb Z}\operatorname{Jac}(C_{\chi,i})(K) \leq r_E(N_\chi) + r_P(N_\chi) \leq 4q_\chi$.
This proves the last inequality.
\end{proof}

\section{Bounds for the number of integral points on elliptic curves}
\label{sec:proofsMain}

For an integral Weierstrass model $\mathcal{W}$ of an elliptic curve $E/K$, given by a cubic equation $f(x, y)=0$ with $f \in \OK[x, y]$, we write $ \Delta(f)$ for its discriminant and $D(f)=|N_{K/\mathbb Q} \Delta(f)|$. The notation $\mathcal W(\mathcal O_{K,S})$ always refers to affine points on this specified equation.

In this section, we give a proof of Theorem \ref{thm:thA}, Theorem \ref{introeng:SzpiroSchmidtGeneral}, Corollay \ref{intro:cor1}, Corollary \ref{intro:cor2} and Corollary \ref{intro:cor3}. 

\begin{proof}[Proof of Theorem A]
Let $S^+=S\cup\{v:v\mid2\}$. We use the morphism $\pi_t:C_t\to E_t$ of Proposition \ref{prop:constantBLegendreCover}. Write $f_t:Z_t\to E_t$ for its Galois closure, put $P_t=\ker((\pi_t)_*:\operatorname{Jac}(C_t)\to E_t)^0$, and write $^{\chi}J_t=\operatorname{Jac}(^{\chi}Z_t)$. Under the identification $E_t\simeq E_{A,B}$ given by $X=x+t$ and $Y=y$, its parameters satisfy:
\[
 A=t-\frac12,\qquad B=\frac1{16},\qquad
 X-A=x+\frac12
\]
Put:
\[
 \mathcal I_{t,S}
 =\{(x+t,y):(x,y)\in E_t(\mathcal O_{K,S})\}
 \subset E_{A,B}(K)\setminus\{0_E\}
\]
For $R\in\mathcal I_{t,S}$, let $[\chi_R]\in H^1(K,S_3)$ be the class of its fibre in the Galois closure $Z_t\to E_t$, and let $L_{\chi_R}$ be its cubic fibre algebra. Define:
\[
 \Theta_{t,S}^{*,\mathrm{irr}}
 =\{[\chi_R]:R\in\mathcal I_{t,S},\
                   L_{\chi_R}\text{ is a field}\}
\]
For $R\in\mathcal I_{t,S}$, the cubic étale algebra $L_{\chi_R}$
is the coordinate algebra of the fibre $\pi_t^{-1}(R)$. Indeed,
$C_t=Z_t/H$ for a subgroup $H\subset S_3$ of order $2$, and the
action of $G_K$ on the three geometric points of this fibre is
the permutation action induced by $\chi_R$ on $S_3/H$. Thus, two
such cubic fibres are isomorphic over $K$ if and only if their
classes in $H^1(K,S_3)$ agree. Consequently, the map
$[\chi_R]\mapsto[L_{\chi_R}]$ identifies
$\Theta_{t,S}^{*,\mathrm{irr}}$ with the set
$\Theta^{\mathrm{irr}}(\mathcal I_{t,S})$ of irreducible cubic
fibre classes in Proposition \ref{prop:unitfibreCount}. The quadratic classes
$\delta_\varphi(R)$ in that proposition are used to bound the
number of these cubic fibre classes. Since $x+\frac12\in\mathcal O_{K,S^+}$ and $B\in\mathcal O_{K,S^+}^{\times}$, that proposition applies with $S^+$ as its set of places. The Legendre curve has full rational $2$-torsion, so it gives:
\[
 |\Theta_{t,S}^{*,\mathrm{irr}}|
 \le 2^{r_{E_t}(K)+1}
       \bigl(3^{|S^+|+1}-1\bigr)
\]

For the lifting argument, choose:
\[
 S_t=M_K^\infty\cup
 \{v\nmid\infty:v(6)\ne0\text{ or }v(t(t-1))\ne0\},
 \qquad T=S\cup S_t
\]
Outside $T$, the parameters satisfy the hypotheses of Proposition \ref{prop:general-arithmetic-models}, and every point in $\mathcal I_{t,S}$ defines a section avoiding the zero section. Proposition \ref{ChevalleyWeilTheorem} therefore lifts each such point to its corresponding twist of $Z_t$.

If $L_{\chi_R}$ is reducible, its degree is $3$, so it has a factor $K$. The fibre of $C_t\to E_t$ at $R$ then has a $K$-point. Consequently:
\[
 E_t(\mathcal O_{K,S})
 \subseteq
 \pi_t(C_t(K))\ \cup\
 \bigcup_{[\chi]\in\Theta_{t,S}^{*,\mathrm{irr}}}
 {}^\chi f_t({}^\chi Z_t(K))
\]
Propositions \ref{prop:equivariantPrym} and \ref{prop:rkbound3torsion} give:
\[
 \begin{aligned}
 \operatorname{rk}_{\mathbb Z}\operatorname{Jac}(C_t)(K)
 &=r_{E_t}(K)+r_{P_t}(K)\\
 \operatorname{rk}_{\mathbb Z}{}^\chi J_t(K)
 &=r_{E_t}(K)+r_{P_t}(L_\chi)-r_{P_t}(K)
 \end{aligned}
\]
By Proposition \ref{prop:constantBLegendreCover}, $P_t$ is $K$-isogenous to $Q_t$, hence $r_{P_t}(K)=r_{Q_t}(K)$ and $r_{P_t}(L_\chi)=r_{Q_t}(L_\chi)$. The uniform Mordell-Lang theorem for curves (see Theorem \ref{th:UML}) yields absolute constants $c_2,c_3>1$ such that:
\[
 \#E_t(\mathcal O_{K,S})
 \le
 c_2^{\,1+r_{E_t}(K)+r_{Q_t}(K)}
 +c_3^{\,1+r_{E_t}(K)}
   \sum_{[\chi]\in\Theta_{t,S}^{*,\mathrm{irr}}}
       c_3^{\,r_{Q_t}(L_\chi)-r_{Q_t}(K)}
\]
where, by convention, the sum is taken to be zero when its index set is empty.
\end{proof}

\begin{proposition}
\label{prop:cubic-model-count}
Let $H$ be a number field of degree $m$, and let $T \subseteq M_H$ be a finite subset containing the archimedean places. Suppose that $A,B\in\mathcal O_{H,T}$ and $6B(A^2-4B)\in\mathcal O_{H,T}^{\times}$. Let $\mathcal E/\mathcal O_{H,T}$ be the model of $E_{A,B}$ in Proposition \ref{prop:general-arithmetic-models}, and put:
\[
 R_{E/H}=
 \prod_{\substack{w\text{ of bad reduction of }E/H\\w\nmid6}}Nw
\]
There are constants $a_m>1$ and $b_m>0$, depending only on $m$, such that:
\[
 \#(\mathcal E\setminus\mathcal O_E)(\mathcal O_{H,T})
 \le a_m^{\,1+|T|}D_H^{b_m}R_{E/H}^{b_m}
\]
\end{proposition}

\begin{proof}
Write $\theta=\theta_{\Pi,T}$. If $\theta$ is empty, Proposition \ref{ChevalleyWeilTheorem} gives the assertion. Thus, assume that $\theta \neq \varnothing$. Set $\mathcal R :=\max_{[\chi]\in\theta} \operatorname{rk}_{\mathbb Z}{}^\chi J(H)$. By Proposition \ref{prop:rkbound3torsion}, one has $r_E(H)\le\mathcal R$.
Let $[\chi] \in \theta$. The degree and ramification bounds of Proposition \ref{prop:tower}, applied over $H$, imply:
\[
 \begin{aligned}
 |T_{N_\chi}|&\le288|T|\\
 t_\chi&\le96|T_f|\\
 r_3(F_\chi)&\le
 96\log_3D_H+95\log_3R_{E/H}+C_m
 \end{aligned}
\]
where $C_m$ depends only on $m$.
It follows that the quantity $q_\chi$ of Proposition \ref{prop:rank} satisfies:
\[
 q_\chi
 \le288|T|+288|T_f|
       +288\log_3D_H+285\log_3R_{E/H}+C_m'
\]
where $C_m'$ depends only on $m$.
The rank bound in Proposition \ref{prop:rank} therefore gives:
\[
 \mathcal R
 \le C_m''\bigl(1+|T|+\log D_H+\log R_{E/H}\bigr)
\]
where $C_m''$ depends only on $m$.

On the smooth Weierstrass model over $\mathcal O_{H,T}$, a section avoiding the zero section has affine coordinates in $\mathcal O_{H,T}$. Thus, Proposition \ref{prop:unitfibreCount} applies to these sections. 
For a section \(R\in(\mathcal E\setminus\mathcal O_E)(\mathcal O_{H,T})\), let \(L_R\) be the cubic étale \(H\)-algebra of the fibre of \(C\to E\) above its generic point. The map associating \([L_R]\) to the class of the \(S_3\)-torsor fibre above \(R\) identifies \(\theta\) with the set of cubic fibre classes counted in Proposition \ref{prop:unitfibreCount}. Indeed, \(H^1(H,S_3)\) classifies cubic étale \(H\)-algebras, and the restriction map \(H^1_{\mathrm{\acute et}}(\mathcal O_{H,T},S_3)\to H^1(H,S_3)\) is injective because \(\mathcal O_{H,T}\) is normal.

Its bound for all cubic fibre classes, together with $\dim_{\mathbb F_2}E(H)[2]\le2$, gives:
\[
 |\theta|
 \le2+2^{r_E(H)+1}\bigl(3^{|T|+1}+1\bigr)
 \le c^{\,1+|T|+\mathcal R}
\]
Now, Proposition \ref{ChevalleyWeilTheorem} gives:
 \begin{align*}
 \#(\mathcal E\setminus\mathcal O_E)(\mathcal O_{H,T}) \le|\theta|c_3^{\,1+\mathcal R} \le c'^{\,1+|T|+\mathcal R} \le a_m^{\,1+|T|}D_H^{b_m}R_{E/H}^{b_m}
 \end{align*}
The constants $c,c'$ are absolute, and the last inequality follows by increasing $a_m,b_m$.
\end{proof}

\begin{proposition}
\label{prop:cubic-conductor-count}
There are constants $a_d>1$ and $b_d>0$, depending only on $d=[K:\mathbb Q]$, such that every integral Weierstrass model $\mathcal{W}$ of $E/K$ given by a cubic equation $f(x, y)=0$ with $f \in \OK[x, y]$, satisfies:
\begin{equation}
\label{eq:cubic-conductor-count}
 \#\mathcal W(\mathcal O_{K,S})
 \le
 a_d^{\,1+|S|+\omega_K(( \Delta(f)))}
 D_K^{b_d}R_{E/K}^{b_d}
\end{equation}
Consequently, for every $\eta>0$, there is $C(K,\eta)>1$ such that:
\begin{equation}
\label{eq:cubic-small-conductor}
 \#\mathcal W(\mathcal O_{K,S})
 \le C(K,\eta)^{\,1+|S|}
       D(f)^\eta N_{E/K}^{b_d}
\end{equation}
\end{proposition}

\begin{proof}
We write the equation:
$$\mathcal W:\quad y^2+a_1xy+a_3y=x^3+a_2x^2+a_4x+a_6, \quad a_1, a_2, a_3, a_4, a_6 \in \OK$$
and we denote by $b_2, b_4, b_6, c_4$ and $c_6$ its usual Weierstrass invariants.
We consider the change of variables:
\[
 X=36x+3b_2,\qquad
 Y=216y+108a_1x+108a_3
\]
and we denote by $W_0$ the resulting integral Weierstrass model. We have:
\[
 \mathcal W_0:\quad Y^2=X^3-27c_4X-54c_6
\]
Set $f_0(x, y) = y^2-X^3-27c_4X-54c_6$. One has $\Delta(f_0) = 6^{12} \Delta(f)$.
Moreover, the change of variables maps $W(\OKs)$ injectively into $W_0(\OKs)$.

Let $H=K(E[2])$ and $n=[H:K]\le6$. The cubic polynomial of $\mathcal W_0$ has three distinct roots $e_1,e_2,e_3\in\mathcal O_H$. Set:
\[
 \begin{gathered}
 x'=X-e_1,\qquad
 \alpha=e_2-e_1,\qquad \beta=e_3-e_1\\
 A=\frac{\alpha+\beta}{2},\qquad
 B=\frac{(\alpha-\beta)^2}{16}
 \end{gathered}
\]
Thus, over $H$, we obtain the following Weierstrass model of $E$:
\[
 Y^2=x'(x'-\alpha)(x'-\beta)
     =x'\bigl((x'-A)^2-4B\bigr),
 \qquad A^2-4B=\alpha\beta
\]
Let $T=S_H\cup\{w:w\mid6 \Delta(f)\}$.
Since the roots are integral and $\Delta(f_0) =16\alpha^2\beta^2(\alpha-\beta)^2$, each of $\alpha,\beta,\alpha-\beta$ is a $T$-unit. Hence $A,B\in\mathcal O_{H,T}$ and $6B(A^2-4B)\in\mathcal O_{H,T}^{\times}$. The preceding changes of variables give an injection:
\[
 \mathcal W(\mathcal O_{K,S}) \hookrightarrow (\mathcal E\setminus\mathcal O_E)(\mathcal O_{H,T})
\]
Moreover:
\[
 |T|\le6|S|+6\omega_K(( \Delta(f)))+12d
\]

The extension $H/K$ is Galois with group contained in $S_3$. By the Néron-Ogg-Shafarevich criterion, it is unramified at every good reduction place away from $2$. At residue characteristics greater than $3$, ramification is tame and the relative discriminant exponent is at most $n-1$. At the places above $2$ and $3$, the different bound used in Proposition \ref{prop:tower}, which follows from Proposition 1 of \cite{OT}), bounds the discriminant norm contribution in terms of $d$. Thus:
\[
 D_H =D_K^nN_{K/\mathbb Q}(\mathfrak d_{H/K}) \le c_dD_K^nR_{E/K}^{n-1} \le c_dD_K^6R_{E/K}^5
\]
Good reduction persists under extension, and $\sum_{w\mid v}f(w/v)\le n$. Consequently:
\[
 R_{E/H}
 \le\prod_{\substack{v\text{ of bad reduction of }E/K\\v\nmid6}}
        (Nv)^n
 =R_{E/K}^n
 \le R_{E/K}^6
\]
Apply Proposition \ref{prop:cubic-model-count} over $H$. Since $[H:\mathbb Q]\le6d$, its constants can be chosen uniformly in terms of $d$. Substituting the last three bounds proves \eqref{eq:cubic-conductor-count}.

Finally, Landau's bound (see Lemma \ref{lem:LandauBound}) gives, for every $\eta>0$:
\[
 a_d^{\,\omega_K(( \Delta(f)))}
 \le c(K,\eta)D(f)^\eta
\]
Using $R_{E/K}\le N_{E/K}$ in \eqref{eq:cubic-conductor-count} and absorbing the fixed factor $D_K^{b_d}$ proves \eqref{eq:cubic-small-conductor}.
\end{proof}

\begin{proof}[Proof of Theorem B]
Fix $\epsilon>0$, let $b_d$ be as in Proposition \ref{prop:cubic-conductor-count}, and choose:
\[
 M\ge\max\left\{1,\frac{2b_d}{\epsilon}\right\}
\]
Let $\mathcal W$ be the quasi-minimal short equation specified in the theorem. It is well-known (\cite{AEC}, Chap. VIII, Ex.8.14.(c)) that $D(f)\le C_KD_{E/K}$ for a constant $C(K)$ only depending on $K$.
Applying \eqref{eq:cubic-small-conductor} with $\eta=\epsilon/2$ gives:
\[
 \#\mathcal W(\mathcal O_{K,S})
 \le C_1(K,\epsilon)^{\,1+|S|}
       D_{E/K}^{\epsilon/2}N_{E/K}^{b_d}
\]
If $N_{E/K}=1$, then $D_{E/K}=1$, and this proves the second alternative for every $S$.

Now, suppose $N_{E/K}>1$, and put $\sigma_{E/K}=\log D_{E/K}/\log N_{E/K}$. If $\sigma_{E/K}>M$, then:
\[
 N_{E/K}^{b_d}
 \le D_{E/K}^{b_d/M}
 \le D_{E/K}^{\epsilon/2}
\]
This again proves the second alternative, with constants independent of $S$.

If $\sigma_{E/K}\le M$, Corollary 4.2 of \cite{hindrysilverman} gives a constant $c(K,M)>0$ such that every non-torsion point satisfies:
\[
 \widehat h_{E,0_E}(P)\ge c(K,M)h_K(E)
\]
Taking $c(K,\epsilon)=c(K,M)$ proves the first alternative.
\end{proof}

\begin{proof}[Proof of Corollary 1]
Use the same value of $M$ as in the proof of Theorem~B. If $N_{E/K}=1$ or $\sigma_{E/K}>M$, that proof gives the second term in the asserted maximum. If $N_{E/K}>1$ and $\sigma_{E/K}\le M$, Theorem 9.1 of \cite{hindrysilverman}, gives:
\[
 \#E(\mathcal O_{K,S})
 \le c(K)^{\,|S|+(1+r_E(K))\sigma_{E/K}}
 \le C(K,M)^{\,1+|S|+r_E(K)}
\]
By enlarging the constant if necessary to cover both cases, we obtain:
\[
 \#E(\mathcal O_{K,S})
 \le
 \max\left\{
 C(K,\epsilon)^{\,1+|S|+r_E(K)},
 C(K,\epsilon)^{\,1+|S|}D_{E/K}^\epsilon
 \right\}
\]
\end{proof}

\begin{proof}[Proof of Corollary 2]
Let $\mathcal W$ be the integral Weierstrass model given by the cubic equation $f(x, y)=0$, with $f \in \OK[x, y]$, and recall that $D(f) = \left|\Norm{K}{\Q} \Delta(f) \right|$. Use the short integral equation $\mathcal W_0$ constructed in the proof of Proposition \ref{prop:cubic-conductor-count}, and let:
\[
 E_0:\quad y_0^2=x_0^3+A_0x_0+B_0
\]
be a quasi-minimal short equation of $E/K$. An origin-preserving $K$-isomorphism between these two short equations has the form:
\[
 X=u^2x_0,\qquad Y=u^3y_0,\qquad
 \Delta(f_0)=u^{12}\Delta_{E_0},
 \qquad u\in K^\times
\]
Set $S'=S\cup\{v:v\mid6 \Delta(f)\}$. At a finite place $v\notin S'$, the integral equation $\mathcal W_0$ has unit discriminant, whereas $\Delta_{E_0}$ is integral. Hence, $12v(u)=-v(\Delta_{E_0})\le0$, and thus $v(u) \leq 0$.
For a point of $\mathcal W(\mathcal O_{K,S})$, its image $(X,Y)$ on $\mathcal W_0$ is integral at such a place, so:
\[
 v(x_0)=v(X)-2v(u)\ge0,\qquad
 v(y_0)=v(Y)-3v(u)\ge0
\]
We obtain an injection:
\[
 \mathcal W(\mathcal O_{K,S})
 \hooklongrightarrow E_0(\mathcal O_{K,S'})
\]
with $|S'|\le|S|+\omega_K(( \Delta(f)))+2d$. Corollary \ref{intro:cor1} with exponent $\epsilon/2$, together with $D_{E/K}\le D(f)$, gives a constant $C_0=C_0(K,\epsilon)>1$ such that:
\[
 \#\mathcal W(\mathcal O_{K,S})
 \le C_0^{\,1+|S'|+r_E(K)}D(f)^{\epsilon/2}
\]
By Landau's bound (see Lemma \ref{lem:LandauBound}), one has:
\[
 C_0^{\,\omega_K(( \Delta(f)))}
 \le C_1(K,\epsilon)D(f)^{\epsilon/2}
\]
Substituting and enlarging the constant if necessary, we obtain:
\[
 \#\mathcal W(\mathcal O_{K,S}) \le C(K,\epsilon)^{\,1+|S|+r_E(K)}D(f)^\epsilon
\]
\end{proof}

For completeness, we include a proof of the following well-known lemma:
\begin{lemma}
\label{lem:cubic-prime-torsion-rank}
Fix a prime $\ell$. There is a constant $B(K,\ell)>0$ such that every elliptic curve $E/K$ with a $K$-rational point of order $\ell$ satisfies:
\[
 r_E(K)\le B(K,\ell)\bigl(1+\omega_K(N_{E/K})\bigr)
\]
\end{lemma}

\begin{proof}
Let $T\in E(K)$ have order $\ell$, put $H=K(\mu_\ell)$, and let $\Sigma$ consist of the archimedean places of $H$, the places above $\ell$, and the bad reduction places of $E/H$. Let $\mathcal E/\mathcal O_{H,\Sigma}$ be the resulting abelian scheme. The Weil pairing gives an exact sequence:
\[
 0\longrightarrow\langle T\rangle
 \longrightarrow\mathcal E[\ell]
 \xrightarrow{\ e_\ell(T,\,\cdot\,)\ }\mu_\ell
 \longrightarrow0
\]
The section $T$ retains order $\ell$ on every fibre because $\ell$ is invertible and the torsion group scheme is finite étale. Since $\mu_\ell\subset H$, a choice of primitive root identifies $\langle T\rangle$ with $\mu_\ell$ over $\mathcal O_{H,\Sigma}$. The long exact cohomology sequence therefore gives:
\[
 \dim_{\mathbb F_\ell}
 H^1_{\mathrm{\acute et}}
   (\mathcal O_{H,\Sigma},\mathcal E[\ell])
 \le
 2\dim_{\mathbb F_\ell}
 H^1_{\mathrm{\acute et}}
   (\mathcal O_{H,\Sigma},\mu_\ell)
\]
As in the unramified Kummer argument of Lemma \ref{lem:etale2descent}, properness extends every $H$-point to a section over $\mathcal O_{H,\Sigma}$. Multiplication by $\ell$ on $\mathcal E$ is finite étale, and its Kummer sequence yields the injective homomorphism:
\[
 E(H)/\ell E(H)
 \hookrightarrow
 H^1_{\mathrm{\acute et}}
   (\mathcal O_{H,\Sigma},\mathcal E[\ell])
\]
The multiplicative Kummer sequence is:
\[
 0\longrightarrow
 \mathcal O_{H,\Sigma}^{\times}/
       \mathcal O_{H,\Sigma}^{\times\ell}
 \longrightarrow
 H^1_{\mathrm{\acute et}}(\mathcal O_{H,\Sigma},\mu_\ell)
 \longrightarrow
 \operatorname{Cl}(\mathcal O_{H,\Sigma})[\ell]
 \longrightarrow0
\]
Since $H$ contains $\mu_\ell$, Dirichlet's theorem then gives:
 \begin{align*}
 r_E(K) \le r_E(H) \le \dim_{\mathbb F_\ell}E(H)/\ell E(H) \le2\bigl(|\Sigma| +\dim_{\mathbb F_\ell}\operatorname{Cl}(\mathcal O_H)[\ell]\bigr)
 \end{align*}
Good reduction persists under extension, whence:
\[
 |\Sigma|
 \le[H:K]\omega_K(N_{E/K})+2[H:\mathbb Q]
\]
Since $[H:K]\leq\varphi(\ell)$, where $\varphi$ denotes Euler's totient function, the result follows after adjusting the constants.
\end{proof}

\begin{proof}[Proof of Corollary 3]
Fix $\epsilon>0$ and choose:
\[
 M\ge\max\left\{1,\frac{2b_d}{\epsilon}\right\}
\]
Equation~\eqref{eq:cubic-small-conductor} with $\eta=\epsilon/2$ gives:
\[
 \#\mathcal W(\mathcal O_{K,S})
 \le C_1(K,\epsilon)^{\,1+|S|}
       D(f)^{\epsilon/2}N_{E/K}^{b_d}
\]
If $N_{E/K}=1$, the desired bound follows. If $N_{E/K}>1$ and $\sigma_{E/K}>M$, then $D_{E/K}\le D(f)$ gives:
\[
 N_{E/K}^{b_d}\le D_{E/K}^{b_d/M}\le D(f)^{\epsilon/2}
\]
This also proves the desired bound.

It remains to consider $N_{E/K}>1$ and $\sigma_{E/K}\le M$. By Merel's Theorem (\cite{Merel}), the order of any torsion point of $E(K)$ divides a constant which depends only on $[K:\Q]$. By Lemma \ref{lem:cubic-prime-torsion-rank}, one has:
\[
 r_E(K)\le B_{K}\bigl(1+\omega_K(N_{E/K})\bigr)
 \le B_{K}\bigl(1+\omega_K(( \Delta(f)))\bigr)
\]
where $B_{K}$ depends only on $K$.
Applying  Corollary \ref{intro:cor2} with exponent $\epsilon/2$, we obtain constants $C_0(K,\epsilon), C_2(K,\epsilon)>1$ such that:
 \begin{align*}
 \#\mathcal W(\mathcal O_{K,S})
 &\leq C_0(K, \epsilon)^{\,1+|S|+r_E(K)}D(f)^{\epsilon/2} \\
 &\leq C_2(K,\epsilon)^{\,1+|S|} \left(C_0(K, \epsilon)^{B_{K,M}}\right)^{\omega_K(( \Delta(f)))} D(f)^{\epsilon/2}
 \end{align*}
By Landau's bound (see Lemma \ref{lem:LandauBound}), one has:
\[
 \left(C_0^{B_{K,M}}\right)^{ \omega_K(( \Delta(f)))} \le C_3(K,\epsilon)D(f)^{\epsilon/2}
\]
Hence, enlarging the constant if necessary to cover all cases, we obtain:
\[
 \#\mathcal W(\mathcal O_{K,S}) \leq C(K,\epsilon)^{\,1+|S|}D(f)^\epsilon
\]
Taking $S=M_K^\infty$ proves the asserted instance of Conjecture \ref{intro:SchmidtDiscriminant}.
\end{proof}

\end{document}